\documentclass[11pt,a4paper]{article}
\usepackage[margin=24mm,headheight=15pt]{geometry}
\usepackage[T1]{fontenc}
\usepackage{lmodern}
\usepackage{amsmath,amssymb,amsthm,mathtools,mathrsfs}
\usepackage{xcolor,hyperref,fancyhdr,enumitem,needspace}
\definecolor{inkblue}{RGB}{27,58,85}
\hypersetup{colorlinks=true,linkcolor=inkblue,citecolor=inkblue,urlcolor=inkblue,
pdftitle={Low Mach number limit for large-data solutions of the rotating compressible Navier\textendash Stokes equations},pdfauthor={Chenxiang Li, Min Li, Yatao Li and Minghua Yang}}
\allowdisplaybreaks[2]\numberwithin{equation}{section}
\newtheorem{theorem}{Theorem}[section]
\newtheorem{proposition}[theorem]{Proposition}
\newtheorem{corollary}[theorem]{Corollary}
\newtheorem{lemma}[theorem]{Lemma}
\theoremstyle{definition}

\newtheorem{remark}[theorem]{Remark}
\newcommand{\R}{\mathbb R}
\newcommand{\Pp}{\mathbb P}
\newcommand{\Qq}{\mathbb Q}
\newcommand{\eps}{\varepsilon}
\newcommand{\om}{\omega}
\newcommand{\LL}{\mathcal L}
\newcommand{\De}{\dot\Delta}
\newcommand{\Sl}{\dot S}
\newcommand{\B}[2]{\dot B^{#1}_{#2,1}}
\newcommand{\Bw}[2]{\dot B^{#1}_{#2,1}(\om)}
\newcommand{\tn}[1]{\widetilde L^{#1}}
\newcommand{\nn}[1]{\left\|#1\right\|}
\newcommand{\dd}{\,\mathrm d}
\DeclareMathOperator{\diver}{div}

\begin{document}
\begin{center}
{\LARGE\bfseries Low Mach number limit
for large-data solutions of \\[4pt] the rotating
compressible Navier--Stokes equations}\par
\vspace{0.8em}
{\large Chenxiang Li, Min Li, Yatao Li and Minghua Yang\textsuperscript{*}}\par
\vspace{0.5em}
\end{center}
\begingroup
\renewcommand{\thefootnote}{\fnsymbol{footnote}}
\footnotetext[1]{Corresponding author.}
\endgroup
\vspace{-0.6em}

\begin{abstract}
Fujii and Watanabe \cite[Remark~2.2(2)]{FW} asked whether their global large-data solutions of the three-dimensional compressible Navier--Stokes-Coriolis system converge to the incompressible rotating flow as the Mach number tends to zero. We prove this limit for each fixed angular velocity of sufficiently large magnitude, under the same assumptions on the initial data. The incompressible part of the velocity converges strongly to the solution of the rotating incompressible Navier--Stokes equations in the critical spaces $\tn\infty(0,\infty;\B{1/2}{2})\cap\tn2(0,\infty;\B{3/2}{2})$ without loss of derivatives. The acoustic variables tend to zero in $\tn2(0,\infty;\B1{3})$, and the density fluctuation $\rho^\eps-1$ tends to zero in $\tn\infty(0,\infty;\B{3/2}{2})$. At low frequencies, acoustic dispersion alone does not control the Coriolis term in $L^1$ in time. We use the continuity equation to absorb a time derivative into the velocity difference and estimate the corrected difference on the whole time half-line, without the time partition used by Fujii \cite{Fujii} in the non-rotating case. At high frequencies, we use the frequency envelope method in the Besov framework developed by Guo, the fourth author of this paper and Zhang \cite{GYZ} to make the tails uniformly small in the Mach number.
\vspace{0.6em}

\noindent\textbf{Keywords:} compressible rotating Navier--Stokes equations; low Mach number limit; critical Besov spaces; frequency envelopes.
\end{abstract}

\medskip
\tableofcontents
\clearpage

\section{Introduction and main result}

We consider the compressible Navier--Stokes--Coriolis equations on $\R^3$ with Mach number $\eps>0$ and angular velocity $\Omega\in\R$. Set $\rho^\eps=1+\eps a^\eps$ and normalize $P'(1)=2\mu+\mu'=1$. The system becomes
\begin{equation}\label{eq:cns}
\begin{cases}
\partial_ta^\eps+\eps^{-1}\diver u^\eps=-\diver(a^\eps u^\eps),\\
\partial_tu^\eps-\LL u^\eps+\Omega e_3\times u^\eps+\eps^{-1}\nabla a^\eps
=-\mathcal N_\eps[a^\eps,u^\eps],\\
(a^\eps,u^\eps)|_{t=0}=(a_0,u_0).
\end{cases}
\end{equation}
Here $e_3=(0,0,1)$, $\LL=\mu\Delta+(\mu+\mu')\nabla\diver$, $\mu>0$, and
\[
 \mathcal N_\eps[a,u]=u\cdot\nabla u+\frac{\eps a}{1+\eps a}\LL u
 +\frac1\eps\left(\frac{P'(1+\eps a)}{1+\eps a}-1\right)\nabla a.
\]
Fix $0<r_0<1/2$ such that $P$ is smooth and $P'>0$ near $[1-r_0,1+r_0]$. Extend $P$ smoothly to positive densities, preserving $P'>0$. Estimate \eqref{eq:positivity-prior} keeps $\rho^\eps$ in $[1-r_0,1+r_0]$, where the extension agrees with $P$. The initial data are independent of $\eps$.

Let $\Pp=I+\nabla\diver(-\Delta)^{-1}$ be the Helmholtz projection and $\Qq=I-\Pp$. Then $\Pp u^\eps$ and $\Qq u^\eps$ are the incompressible and potential parts of the velocity, and $(a^\eps,\Qq u^\eps)$ are the acoustic variables. The limit system is
\begin{equation}\label{eq:ins}
\begin{cases}
\partial_tv-\mu\Delta v+\Omega\Pp(e_3\times v)=-\Pp(v\cdot\nabla v),\\
\diver v=0,\qquad v|_{t=0}=\Pp u_0.
\end{cases}
\end{equation}
The critical Besov theory for the non-rotating compressible system goes back to Danchin \cite{D00}, who proved global well-posedness near a constant state. Charve and Danchin \cite{CD} and Chen, Miao and Zhang \cite{CMZ} extended the theory to $L^p$ spaces, allowing highly oscillating initial velocities. In three dimensions, Guo, Song and the fourth author of this paper \cite{GSY} proved global well-posedness for $2\le p<6$, assuming smallness of both the critical norm of the initial data and the low-frequency norm of the initial density perturbation and momentum.

For the low Mach number limit, Desjardins and Grenier \cite{DG} used Strichartz estimates for global weak solutions with ill-prepared data in the whole space. Danchin \cite{D02} treated small data in critical spaces and, under additional regularity, large data on the lifespan of the incompressible solution. Danchin and He \cite{DH} developed the $L^p$ critical theory, retaining $L^2$ based spaces for the low-frequency acoustic estimates.

Fujii \cite{Fujii} obtained global existence and the low Mach number limit for large data, provided the divergence-free initial velocity generates a global incompressible solution with suitable critical bounds. He proved convergence rates below critical regularity and strong convergence in $L^q$ based critical spaces for admissible $q>2$. For small data without rotation, Ogino \cite{Ogino} proved the $L^2$ based endpoint: the incompressible part of the velocity converges in $\tn\infty(0,\infty;\B{1/2}{2})\cap L^1(0,\infty;\B{5/2}{2})$, together with convergence of its time derivative in $L^1(0,\infty;\B{1/2}{2})$. His proof uses maximal regularity for the heat equation and acoustic Strichartz estimates.

For the rotating incompressible equations, Hieber and Shibata \cite{HS} constructed global mild solutions for small $H^{1/2}(\R^3)$ data, with smallness independent of the angular velocity. Iwabuchi and Takada \cite{IT} allowed data of arbitrary size at the cost of a rotation threshold depending on the initial profile. Further dispersive estimates were obtained by Koh, Lee and Takada \cite{KLT}.

Feireisl, Gallagher and Novotn\'y \cite{FGN} and Feireisl, Gallagher, G\'erard-Varet and Novotn\'y \cite{FGGN} studied simultaneous low Mach number and fast rotation limits for weak solutions in a horizontally unbounded layer. Their two-dimensional limit equations depend on the relative scaling of the singular parameters. Here rotation is fixed, and the limit remains three-dimensional.

Fujii and Watanabe \cite{FWlong} constructed large-data strong solutions for compressible rotating flows in the whole space on any prescribed finite time interval, for sufficiently fast rotation and small Mach number. Their subsequent global existence theorem \cite{FW} combines acoustic and rotational dispersion with the weak dissipation at low frequencies.

We work with the global solutions of Fujii and Watanabe \cite{FW}. The initial data are fixed and satisfy
\begin{equation}\label{eq:data}
 a_0\in\dot B^{-3/2}_{2,\infty}\cap\B{3/2}{2},\qquad
 u_0\in\dot B^{-3/2}_{2,\infty}\cap\B{1/2}{2}.
\end{equation}
No smallness is imposed in \eqref{eq:data}. Appendix \ref{sec:analytic-tools} gives the function spaces and some notations used below, following \cite{DH,FW,GYZ}.

\Needspace{15\baselineskip}
\begin{theorem}[Fujii--Watanabe {\cite[Theorem~2.1]{FW}}]\label{thm:FW-global}
Under \eqref{eq:data}, there are constants $\Omega_0,c_0>0$, depending on the initial data and the physical parameters, such that \eqref{eq:cns} has a unique global strong solution whenever
\begin{equation}\label{eq:FW-parameter-range}
 \Omega_0\le |\Omega|\le\frac{c_0}{\eps}.
\end{equation}
The solution satisfies
\begin{equation}\label{eq:FW-solution-class}
\begin{aligned}
 a^\eps&\in\widetilde C\bigl([0,\infty);\dot B^{-3/2}_{2,\infty}\cap\B{3/2}{2}\bigr),\\
 u^\eps&\in\widetilde C\bigl([0,\infty);\dot B^{-3/2}_{2,\infty}\cap\B{1/2}{2}\bigr)
          \cap L^1_{\mathrm{loc}}\bigl([0,\infty);\B{5/2}{2}\bigr),
\end{aligned}
\end{equation}
and $1+\eps a^\eps(t,x)>0$ for all $(t,x)\in[0,\infty)\times\R^3$.
\end{theorem}

For fixed $|\Omega|\ge\Omega_0$, condition \eqref{eq:FW-parameter-range} holds for $0<\eps\le c_0/|\Omega|$. Fujii and Watanabe \cite[Remark~2.2(2)]{FW} anticipate that these solutions converge to the flow governed by \eqref{eq:ins}. We prove convergence at critical velocity regularity on $(0,\infty)$, after increasing the rotation threshold.

The negative-order assumption  \eqref{eq:data} controls the very low frequencies and implies $u_0\in L^2\cap\B{-1/2}{2}$. Indeed, for $j\le0$,
\[
 \|\De_j u_0\|_2\le2^{3j/2}\|u_0\|_{\dot B^{-3/2}_{2,\infty}},
\]
whereas for $j>0$, both $\|\De_j u_0\|_2$ and $2^{-j/2}\|\De_j u_0\|_2$ are bounded by $2^{j/2}\|\De_j u_0\|_2$. Both sums converge by \eqref{eq:data}. Since $\Pp$ is bounded on $L^2$ and $\B{1/2}{2}\hookrightarrow\dot H^{1/2}$, the initial velocity $\Pp u_0$ also meets the hypothesis of \cite[Theorem 1.4]{IT}, which gives a global incompressible solution for sufficiently fast rotation.

\Needspace{14\baselineskip}
\begin{theorem}[Global-in-time low Mach number limit]\label{thm:main}
Assume \eqref{eq:data}. There exists a threshold $\Omega_*\ge\Omega_0$, depending on the fixed initial profiles $(a_0,u_0)$, the viscosity coefficients, the pressure law near $1$ and $r_0$, but not on $\eps$. For each fixed $|\Omega|\ge\Omega_*$, there is $0<\eps_*(\Omega)\le\min\{1,c_0/|\Omega|\}$ with the following property. The unique strong solution $(a^\eps,u^\eps)$ provided by Theorem \ref{thm:FW-global} exists globally for $0<\eps\le\eps_*(\Omega)$ and satisfies $1-r_0\le\rho^\eps(t,x)\le1+r_0$. Let $v$ be the global strong solution of \eqref{eq:ins}. As $\eps\downarrow0$, the following strong convergences hold.

\smallskip
\noindent\textup{(i) Vanishing of the acoustic variables.}
\begin{equation}\label{eq:limitac}
 (a^\eps,\Qq u^\eps)\longrightarrow0
 \quad\text{in }\tn2(0,\infty;\B1{3}).
\end{equation}
\noindent\textup{(ii) Convergence of the incompressible part of the velocity.}
\begin{equation}\label{eq:limitp}
 \Pp u^\eps-v\longrightarrow0
 \quad\text{in }\tn\infty(0,\infty;\B{1/2}{2})
                    \cap\tn2(0,\infty;\B{3/2}{2}).
\end{equation}
\noindent\textup{(iii) Convergence of the density to the constant state.}
\begin{equation}\label{eq:limitrho}
 \rho^\eps-1\longrightarrow0
 \quad\text{in }\tn\infty(0,\infty;\B{3/2}{2}).
\end{equation}
In particular, $u^\eps-v\to0$ in $\tn2(0,\infty;\B1{3})$.
\end{theorem}

\begin{remark}\label{rem:method}
Theorem \ref{thm:main} answers the question raised in \cite[Remark~2.2(2)]{FW} for each fixed $|\Omega|\ge\Omega_*$. We retain the initial-data assumptions of Fujii and Watanabe but allow a larger rotation threshold. The convergence without loss of derivatives in \eqref{eq:limitp} concerns $\Pp u^\eps$. Since $u^\eps(0)-v(0)=\Qq u_0$, the same time-uniform convergence cannot hold for the full velocity when $\Qq u_0\ne0$. On every finite interval, the projected difference also converges in $L^1(0,T;\B{5/2}{2})$ (Corollary \ref{cor:finite-dissipation}).

To prove the strong low Mach number limit in \(L^q\)-based critical Besov spaces for the non-rotating system, Fujii \cite{Fujii} divides the time half-line into intervals on which the relevant norms of the incompressible solution are small enough to absorb the nonlinear terms. He chooses a frequency cutoff so that the high-frequency contributions of the initial data and the nonlinear forcing of the incompressible solution are sufficiently small to control the accumulated error over all intervals. Here we use the frequency envelope method of Guo, the fourth author of this paper and Zhang \cite{GYZ} to make the high-frequency tails uniformly small. A correction from the continuity equation then allows us to estimate the low-frequency velocity difference on $(0,\infty)$ without such a time partition.
\end{remark}

\medskip
\noindent\textbf{Main difficulties.}
The convergence in \eqref{eq:limitp} must be proved in the critical norm itself. A uniform bound in the unweighted critical norm alone does not imply
\[
 \lim_{N\to\infty}\sup_{0<\eps\le\eps_*}
 \sum_{j\ge N}2^{j/2}\|\De_j\Pp u^\eps\|_{L^\infty(0,\infty;L^2)}=0.
\]
Hence convergence on each fixed frequency band is insufficient. Propagating a frequency envelope is also nontrivial for large data: the coefficients of the weighted nonlinear terms cannot be absorbed using the critical energy bound alone.

Rotation creates a further obstruction in the equation for $\Pp u^\eps-v$. After applying $\Pp$ to \eqref{eq:cns} and subtracting \eqref{eq:ins}, the term $\Omega\Pp(e_3\times(\Pp u^\eps-v))$ cancels in the dyadic $L^2$ energy estimate, but $-\Omega\Pp(e_3\times\Qq u^\eps)$ remains as a source. The acoustic estimate gives smallness in $L^2$ in time, whereas the Stokes estimate requires the source in $L^1(0,\infty;\B{1/2}{2})$. Even with a fixed spatial norm, Cauchy--Schwarz on $(0,T)$ introduces $T^{1/2}$ and cannot give uniform control on $(0,\infty)$.

The very low frequencies require separate control. For $2^j\le|\Omega|\eps$, \eqref{eq:lowinput} has only $\ell^\infty$ summability and does not yield a global $L^1\B{5/2}{2}$ bound. The correction derived from the continuity equation contains $\nabla\Delta^{-1}$, whose dyadic factor $2^{-j}$ grows as $j\to-\infty$. Its prefactor $\eps$ alone therefore does not control the contribution near zero frequency. These terms must be estimated under \eqref{eq:data}, without imposing additional regularity.

\medskip
\noindent\textbf{Outline of the proof.}
All time norms below are over $(0,\infty)$. Constants may depend on $\Omega$, the data and the weight; $C$ is independent of $N,\eps$.

Choose a slowly increasing weight $\om_j\uparrow\infty$ with finite initial weighted norms by Lemma \ref{lem:choose-weight}. Propositions \ref{hyp:weighted} and \ref{prop:incomp} propagate it for both flows, uniformly in $\eps$. For the compressible flow, the small auxiliary norms of \cite{FW} allow absorption even when the critical energy is large. Estimate \eqref{eq:z-tail-new} then gives
\[
 \|(I-\Sl_N)(\Pp u^\eps-v)\|_{\tn\infty\B{1/2}{2}\cap\tn2\B{3/2}{2}}
 \le \frac{C}{\om_N}.
\]

For fixed $N$ and $0<\eps\le\eps_N$ as in \eqref{eq:admissible-cutoffs}, the band selected by $\Sl_N-\Sl_{-N}$ lies between $|\Omega|\eps$ and $\beta_0/\eps$. Lemma \ref{prop:acoustic-cutoff} gives
\[
 \|(\Sl_N-\Sl_{-N})(a^\eps,\Qq u^\eps)\|_{\tn2\B1{3}}
 \le C2^{31N/10}\eps^{1/10}.
\]
Solving the continuity equation for $\diver u^\eps$ and applying $-\Omega\Pp(e_3\times\nabla\Delta^{-1}\cdot)$ yields \eqref{eq:rotidentity}:
\[
\begin{aligned}
-\Omega\Pp(e_3\times\Qq u^\eps)
&=\eps\Omega\partial_t\Pp(e_3\times\nabla\Delta^{-1}a^\eps)
+\eps\Omega\Pp(e_3\times\Qq(a^\eps u^\eps)).
\end{aligned}
\]
The product $a^\eps u^\eps$ belongs to $L^1\B{1/2}{2}$ by \eqref{eq:critical-product} and the two $\tn2$ bounds in \eqref{eq:unweighted}. We absorb the time derivative into the unknown and apply the energy estimate to
\[
 \Sl_N(I-\Sl_{-N})
 \bigl(\Pp u^\eps-v-\eps\Omega\Pp(e_3\times\nabla\Delta^{-1}a^\eps)\bigr).
\]
The negative-order bounds give an error of order $2^{-N}$ at the very low frequencies. For fixed $N$, the correction sources tend to zero by Lemma \ref{lem:rG-new}. In the projected convection term, $\Qq u^\eps$ is a gradient, so \eqref{eq:mixed-projection} leaves derivatives only on $\Pp u^\eps$. Lemma \ref{lem:R-quant-new} then bounds the nonlinear remainder by the acoustic and density errors. The low-frequency difference estimate of Lemma \ref{prop:lowdiff-new} and the high-frequency bound \eqref{eq:z-tail-new} thus give
\[
 \limsup_{\eps\downarrow0}
 \|\Pp u^\eps-v\|_{\tn\infty\B{1/2}{2}\cap\tn2\B{3/2}{2}}
 \le C\bigl(2^{-N}+\om_N^{-1}\bigr)
 \xrightarrow[N\to\infty]{}0.
\]
The acoustic estimate \eqref{eq:acmodulus} and the density estimate \eqref{eq:density-closure} give
\[
\begin{aligned}
 \|(a^\eps,\Qq u^\eps)\|_{\tn2\B1{3}}
 &\le C\bigl(2^{-N}+\om_N^{-1}\bigr)+C2^{31N/10}\eps^{1/10},\\
 \|\rho^\eps-1\|_{\tn\infty\B{3/2}{2}}
 &\le C\bigl(\eps2^N+\om_N^{-1}\bigr).
\end{aligned}
\]
The same order of limits proves \eqref{eq:limitac} and \eqref{eq:limitrho}. On each fixed frequency band, interpolation between the $L^1_tL^3_x$ bound in \eqref{eq:bandL1} and the $L^6_tL^3_x$ estimate in \eqref{eq:bandL6-explicit} gives convergence in $L^2_tL^3_x$, as in \eqref{eq:bandL2}. If $(a_0,\Qq u_0)\ne(0,0)$, the acoustic variables cannot converge to zero uniformly in time up to $t=0$.

Section \ref{sec:linear} contains the linear estimates, and Section \ref{sec:proof} proves the uniform bounds and Theorem \ref{thm:main}. Appendix \ref{sec:analytic-tools} collects the function spaces, frequency weights and nonlinear estimates.

\section{Linear estimates}\label{sec:linear}
We use the dyadic blocks and space-time norms of Appendix \ref{sec:analytic-tools}. In this section, $C=C(a_1,\ldots,a_n)$ means that, for the fixed Littlewood--Paley decomposition, $C$ depends only on the quantities
$a_1,\ldots,a_n$. Unless otherwise stated, it is independent of $\eps$, $\Omega$, the time interval and the weight truncation.

\begin{lemma}\label{lem:stokes}
Let $I\subset[0,\infty)$ be an interval, $s=\pm1/2$, and let $\om$
satisfy \eqref{eq:weight}. Then there exists a positive constant $C=C(\mu)$ such that
\begin{equation}\label{eq:stokes-proved}
 \|w\|_{\tn\infty(I;\Bw{s}{2})}+\|w\|_{L^1(I;\Bw{s+2}{2})}
 \le C\bigl(\|w(\inf I)\|_{\Bw{s}{2}}+\|F\|_{L^1(I;\Bw{s}{2})}\bigr)
\end{equation}
for solutions of
\[
\begin{cases}
 \partial_t w-\mu\Delta w+\Omega\Pp(e_3\times w)=F,\\
 \diver w=\diver F=0.
\end{cases}
\]
 The same estimate holds for $\partial_t w-\LL w=F$, without the divergence-free conditions.
\end{lemma}
\begin{proof}
Let $S_\Omega(t)$ denote the solution operator for
$\partial_t w-\mu\Delta w+\Omega\Pp(e_3\times w)=0$ on divergence-free
vector fields.
The Stokes--Coriolis semigroup has the representation \cite[Proposition 2.1]{HS}
\begin{equation}\label{eq:stokes-symbol}
 \widehat{S_\Omega(t)f}(\xi)
 =e^{-\mu t|\xi|^2}
  \left[\cos\!\left(\Omega t\frac{\xi_3}{|\xi|}\right)\widehat f(\xi)
       -\sin\!\left(\Omega t\frac{\xi_3}{|\xi|}\right)
          \frac{\xi}{|\xi|}\times\widehat f(\xi)\right],\qquad \diver f=0.
\end{equation}
For $\xi\ne0$, $w\mapsto(\xi/|\xi|)\times w$ is skew-adjoint on $\xi^\perp$ and squares to $-I$. The bracketed operator in \eqref{eq:stokes-symbol} is an isometry on this plane.
Plancherel gives
\begin{equation}\label{eq:stokes-dyadic-decay}
 \|\De_jS_\Omega(t)f\|_2
 \le e^{-c\mu2^{2j}t}\|\De_jf\|_2.
\end{equation}
 Duhamel's formula gives
\[
 \|w_j(t)\|_2\le e^{-c\mu2^{2j}(t-t_0)}\|w_j(t_0)\|_2
 +\int_{t_0}^t e^{-c\mu2^{2j}(t-\tau)}\|F_j(\tau)\|_2\dd\tau,
 \qquad t_0=\inf I.
\]
Taking the supremum in $t$ and integrating in $t$, with
$\int_0^\infty e^{-c\mu2^{2j}t}\dd t=(c\mu2^{2j})^{-1}$, gives
\begin{equation}\label{eq:stokes-dyadic-energy}
 \|w_j\|_{L^\infty(I;L^2)}+\mu2^{2j}\|w_j\|_{L^1(I;L^2)}
 \le C\bigl(\|w_j(t_0)\|_2+\|F_j\|_{L^1(I;L^2)}\bigr).
\end{equation}
Alternatively, testing the localized equation by $w_j$ gives the same estimate, since $\Pp w_j=w_j$ and
\[
 \langle\Pp(e_3\times w_j),w_j\rangle=\langle e_3\times w_j,w_j\rangle=0.
\]
For the Lam\'e equation, using $2\mu+\mu'=1$, we obtain $-\widehat{\LL}(\xi)=\mu|\xi|^2\widehat{\Pp}(\xi)+|\xi|^2\widehat{\Qq}(\xi)$. Plancherel and \eqref{eq:localization} give
\begin{equation}\label{eq:lame-dyadic}
 \frac{\dd}{\dd t}\|w_j\|_2+c\min\{\mu,1\}\,2^{2j}\|w_j\|_2
 \le\|F_j\|_2.
\end{equation}
At zeros of $\|w_j\|_2$, use $(\|w_j\|_2^2+\eta^2)^{1/2}$ and let $\eta\downarrow0$. Integrating \eqref{eq:lame-dyadic} and summing with weight $\om_j2^{js}$ proves the Lam\'e estimate. The same summation in \eqref{eq:stokes-dyadic-energy} proves \eqref{eq:stokes-proved}.
\end{proof}

For the compressible estimates, consider
\begin{equation}\label{eq:linear-system}
\begin{cases}
 \partial_ta+\eps^{-1}\diver u=f,\\
 \partial_tu-\LL u+\Omega e_3\times u+\eps^{-1}\nabla a=g.
\end{cases}
\end{equation}
Fix $\beta_0>1$ sufficiently large, and assume $0<\eps\le1$ and $|\Omega|\eps^2\le1$. Then $|\Omega|\eps<\beta_0/\eps$.

\begin{lemma}\label{lem:middle}
For each fixed $B>0$, there are constants $C=C(\mu,B)>0$ and $c=c(\mu,B)>0$ such that the solution of \eqref{eq:linear-system} satisfies, for $0<\eps|\xi|\le B$,
\begin{equation}\label{eq:fourier-proved}
\begin{aligned}
 |(\widehat a,\widehat u)(t,\xi)|
 &\le Ce^{-c\frac{|\xi|^4}{|\xi|^2+\Omega^2\eps^2}t}|(\widehat a_0,\widehat u_0)(\xi)|+C\int_0^t e^{-c\frac{|\xi|^4}{|\xi|^2+\Omega^2\eps^2}(t-s)}
                  |(\widehat f,\widehat g)(s,\xi)|\,\dd s.
\end{aligned}
\end{equation}
Consequently, for $|\Omega|\eps<2^j\le\beta_0/\eps$, one has, with $C=C(\mu,\beta_0)$,
\begin{equation}\label{eq:middle-block}
 \|(a_j,u_j)\|_{L^\infty_TL^2}
 +2^{2j}\|(a_j,u_j)\|_{L^1_TL^2}
 \le C\bigl(\|(a_{0,j},u_{0,j})\|_2+
                       \|(f_j,g_j)\|_{L^1_TL^2}\bigr).
\end{equation}

\end{lemma}
\begin{proof}
In \cite[Lemma~3.2 and (3.2), pp.~6--7]{FW}, take the lower and upper cutoff parameters to be $\frac{3}{2\eps}$ and $\max\{2,B/2\}$, respectively. Since $|\Omega|\eps^2\le1$, we have
$|\Omega|\eps\le\frac1\eps<\frac{3}{2\varepsilon}<\frac{\max\{2,B/2\}}{\eps}$ and $B\le2\max\{2,B/2\}$. Then the cited pointwise bound gives \eqref{eq:fourier-proved} throughout $0<\eps|\xi|\le B$. If $|\Omega|\eps<2^j\le\beta_0/\eps$, then $(3/4)2^j\le|\xi|\le2^{j+1}$ on the $j$th annulus. Hence $\eps|\xi|\le2\beta_0$ and
\[
 \frac{|\xi|^4}{|\xi|^2+\Omega^2\eps^2}
 \ge \frac{|\xi|^4}{|\xi|^2+2^{2j}}
 \ge \frac{(3/4)^4}{1+(3/4)^2}\,2^{2j}
 =\frac{81}{400}\,2^{2j}.
\]
Insert these two bounds into \eqref{eq:fourier-proved}, with $B=2\beta_0$. Plancherel's theorem, Minkowski's inequality, and $\int_0^\infty e^{-c2^{2j}t}\dd t=c^{-1}2^{-2j}$ then give \eqref{eq:middle-block}.
\end{proof}

At high frequencies, we follow \cite[Lemma~3.4]{FW} and retain $f_j+u\cdot\nabla a_j$ to cancel the leading transport derivative. Its use for the solutions of Theorem \ref{thm:FW-global} is justified in Proposition \ref{hyp:weighted}.

\begin{lemma}\label{lem:high-full}
Let $|\Omega|\eps^2\le1$ and $2^j>\beta_0/\eps$. For $\beta_0$ sufficiently large, there exists $C=C(\mu,\beta_0)>0$ such that every sufficiently regular solution $(a,u)$ of \eqref{eq:linear-system} on $(0,T)$ satisfies
\begin{equation}\label{eq:highblock}
\begin{aligned}
&\eps2^j\|a_j\|_{L^\infty_TL^2}
+\eps^{-1}2^j\|a_j\|_{L^1_TL^2}
+\|u_j\|_{L^\infty_TL^2}
+2^{2j}\|u_j\|_{L^1_TL^2}\\
&\quad\le C\bigl(\eps2^j\|a_{0,j}\|_2+\|u_{0,j}\|_2
+\|f_j,g_j\|_{L^1_TL^2}\bigr)\\
&\qquad+C\eps2^j\|f_j+u\cdot\nabla a_j\|_{L^1_TL^2}
+C\eps2^j\int_0^T\|\diver u\|_\infty\|a_j\|_2\,\dd t .
\end{aligned}
\end{equation}
\end{lemma}
\begin{proof}
Set $w=u+\eps^{-1}\nabla(-\Delta)^{-1}a$. By
\[
 \diver\nabla(-\Delta)^{-1}=-I,\qquad
 \nabla(-\Delta)^{-1}\diver=-\Qq,\qquad
 \LL\nabla(-\Delta)^{-1}=-(2\mu+\mu')\nabla=-\nabla,
\]
we get $\diver w=\diver u-\eps^{-1}a$. Substituting both equations of \eqref{eq:linear-system} into $\partial_t w-\LL w$ gives
\[
 \partial_tw-\LL w
 =g-\Omega e_3\times u-\eps^{-1}\nabla a
   +\eps^{-1}\nabla(-\Delta)^{-1}(f-\eps^{-1}\diver u)-\eps^{-1}\LL\nabla(-\Delta)^{-1}a,
\]
Canceling the pressure terms in \eqref{eq:linear-system} yields
\begin{equation}\label{eq:effective}
\begin{cases}
\eps\partial_t a+\eps^{-1}a=\eps f-\diver w,\\
\partial_t w-\LL w
=\eps^{-1}\nabla(-\Delta)^{-1}f+g-\Omega e_3\times u+\eps^{-2}\Qq u.
\end{cases}
\end{equation}
Apply $\De_j$ to the first equation, add $\eps u\cdot\nabla a_j$ to both sides, and take the $L^2$ scalar product with $a_j$. Integration by parts gives
\[
 \frac\eps2\frac{\dd}{\dd t}\|a_j\|_2^2+\eps^{-1}\|a_j\|_2^2
 \le\bigl(C2^j\|w_j\|_2+\eps\|f_j+u\cdot\nabla a_j\|_2\bigr)\|a_j\|_2
       +\frac\eps2\|\diver u\|_\infty\|a_j\|_2^2,
\]
Divide by the regularized norm and integrate over $(0,T)$. Passing to the limit as in \eqref{eq:lame-dyadic} yields
\begin{equation}\label{eq:effective-density-bound}
\begin{aligned}
\eps\|a_j\|_{L^\infty_TL^2}+\eps^{-1}\|a_j\|_{L^1_TL^2}
\le{}&C\eps\|a_{0,j}\|_2+C2^j\|w_j\|_{L^1_TL^2}\\
&+C\eps\|f_j+u\cdot\nabla a_j\|_{L^1_TL^2}\\
&+C\eps\int_0^T\|\diver u\|_\infty\|a_j\|_2\,\dd t .
\end{aligned}
\end{equation}
For the second equation of \eqref{eq:effective}, the integrated estimate \eqref{eq:lame-dyadic} and the multiplier bounds \eqref{eq:localization} give
\begin{equation}\label{eq:effective-velocity-bound}
\begin{aligned}
\|w_j\|_{L^\infty_TL^2}+c2^{2j}\|w_j\|_{L^1_TL^2}
\le{}&C\|w_{0,j}\|_2+C\eps^{-1}2^{-j}\|f_j\|_{L^1_TL^2}\\
&+C\|g_j\|_{L^1_TL^2}
+C(|\Omega|+\eps^{-2})\|u_j\|_{L^1_TL^2}.
\end{aligned}
\end{equation}
Since $u_j=w_j-\eps^{-1}\nabla(-\Delta)^{-1}a_j$, the multiplier estimate \eqref{eq:localization} gives
\[
 \|u_j\|_{L^1_TL^2}
 \le\|w_j\|_{L^1_TL^2}+C\eps^{-1}2^{-j}\|a_j\|_{L^1_TL^2}.
\]
Moreover, $|\Omega|\eps^2\le1$ and $\eps2^j>\beta_0\ge1$ imply
\[
 \frac{|\Omega|+\eps^{-2}}{2^{2j}}\le2\beta_0^{-2},
 \qquad \eps^{-1}2^{-j}\le\beta_0^{-1},
 \qquad
 \|w_{0,j}\|_2\le\|u_{0,j}\|_2+C\beta_0^{-2}\eps2^j\|a_{0,j}\|_2.
\]
Multiply \eqref{eq:effective-density-bound} by $\gamma2^j$, where $0<\gamma\le1$, and add \eqref{eq:effective-velocity-bound}. The preceding bounds yield
\[
\begin{aligned}
&\gamma\eps2^j\|a_j\|_{L^\infty_TL^2}
 +\gamma\eps^{-1}2^j\|a_j\|_{L^1_TL^2}
 +\|w_j\|_{L^\infty_TL^2}+c2^{2j}\|w_j\|_{L^1_TL^2}\\
&\quad\le C\bigl(\eps2^j\|a_{0,j}\|_2+\|u_{0,j}\|_2
                    +\|f_j,g_j\|_{L^1_TL^2}\bigr)\\
&\qquad+C\eps2^j\|f_j+u\cdot\nabla a_j\|_{L^1_TL^2}
 +C\eps2^j\int_0^T\|\diver u\|_\infty\|a_j\|_2\,\dd t\\
&\qquad+C\gamma2^{2j}\|w_j\|_{L^1_TL^2}
 +C\beta_0^{-2}\bigl(2^{2j}\|w_j\|_{L^1_TL^2}
                         +\eps^{-1}2^j\|a_j\|_{L^1_TL^2}\bigr).
\end{aligned}
\]
Here $C$ is independent of $\gamma,\beta_0$. Choose $\gamma$ so that $C\gamma\le c/4$, and then choose $\beta_0$ so that $C\beta_0^{-2}\le\min\{c/4,\gamma/2\}$. The last line is absorbed on the left. Finally,
\[
\begin{aligned}
 \|u_j\|_{L^\infty_TL^2}
 &\le\|w_j\|_{L^\infty_TL^2}
       +C\beta_0^{-2}\eps2^j\|a_j\|_{L^\infty_TL^2},\\
 2^{2j}\|u_j\|_{L^1_TL^2}
 &\le2^{2j}\|w_j\|_{L^1_TL^2}
       +C\eps^{-1}2^j\|a_j\|_{L^1_TL^2}.
\end{aligned}
\]
These inequalities prove \eqref{eq:highblock}.

\end{proof}

On a fixed frequency band, we include viscosity and rotation in the sources of the acoustic system
\begin{equation}\label{eq:acoustic}
\begin{cases}
 \partial_ta+\eps^{-1}\diver \Qq u=f,\\
 \partial_t\Qq u+\eps^{-1}\nabla a=g,\\
 \Qq g=g.
\end{cases}
\end{equation}

\begin{lemma}\label{lem:strichartz}
For a solution of \eqref{eq:acoustic} on $(0,T)$, $0<T\le\infty$, each dyadic block satisfies
\begin{equation}\label{eq:dyadic-acoustic}
 \|\De_j(a,\Qq u)\|_{L^6L^3}
 \le C\eps^{1/6}2^{j/3}
 \bigl(\|\De_j(a_0,\Qq u_0)\|_2
       +\|\De_j(f,g)\|_{L^1L^2}\bigr).
\end{equation}
In particular,
\begin{equation}\label{eq:strichartz}
 \|(\Sl_N-\Sl_{-N})(a,\Qq u)\|_{L^6L^3}
 \le C\eps^{1/6}
 \bigl(\|(\Sl_N-\Sl_{-N})(a_0,\Qq u_0)\|_{\B{1/3}{2}}
       +\|(\Sl_N-\Sl_{-N})(f,g)\|_{L^1\B{1/3}{2}}\bigr),
\end{equation}
with constants independent of $T,\eps,j$ and $N$.

\end{lemma}
\begin{proof}
Set $d=|\nabla|^{-1}\diver\Qq u$. Then $\Qq u=-\nabla|\nabla|^{-1}d$, and \eqref{eq:acoustic} gives
\[
 \begin{cases}
 \partial_t a+\eps^{-1}|\nabla|d=f,\\
 \partial_t d-\eps^{-1}|\nabla|a=|\nabla|^{-1}\diver g .
 \end{cases}
\]
Apply the acoustic Strichartz estimate of Danchin \cite[Proposition~2.2]{D02}, also used in \cite{DH}, with space exponent $p=3$, time exponent $r=6$ and data index $s=1/3$. In dimension three,
\[
 \frac{2}{r}=2\left(\frac12-\frac1p\right)=\frac13,
 \qquad s+3\left(\frac1p-\frac12\right)+\frac1r=0 .
\]
The estimate therefore gives the $L^6(0,T;\B0{3})$ norm with factor $\eps^{1/6}$. Apply it to the $j$th block. On that annulus the $\B{1/3}{2}$ norm of the data and sources is bounded by $C2^{j/3}$ times their $L^2$ norm. The embedding $\B0{3}\hookrightarrow L^3$ and boundedness of the Riesz transforms give \eqref{eq:dyadic-acoustic}. Applying the same estimate to the system after $\Sl_N-\Sl_{-N}$, which commutes with all its operators, gives \eqref{eq:strichartz}.
\end{proof}

\section{Uniform estimates and the low Mach number limit}\label{sec:proof}
Throughout this section, constants may depend on the viscosity coefficients, $r_0$, the pressure law on $[1-r_0,1+r_0]$, the fixed frequency cutoffs and the exponent $\delta_0$ in \eqref{eq:weight}. We suppress these dependencies. In the uniform estimates, the constants are independent of $\eps$, the time interval, the dyadic cutoff indices and the weight truncation $L$; dependence on the fixed angular velocity or the solution norms is indicated where it occurs.

\subsection{Uniform estimates in weighted Besov spaces}

Choose the weight from Lemma \ref{lem:choose-weight} and set
\[
 M=1+C\Bigl(\|a_0\|_{\dot B^{-3/2}_{2,\infty}\cap\B{3/2}{2}}
          +\|u_0\|_{\dot B^{-3/2}_{2,\infty}\cap\B{1/2}{2}}\Bigr).
\]
Let $\beta>1$ be the high-frequency threshold in \cite[Definition~5.1]{FW}. On $(0,T)$, the energy norm in that definition is
\[
\begin{aligned}
 \|(a,u)\|_{\mathscr E_{\Omega,\eps}(T)}={}&
 \|(a,u)\|_{\tn\infty_T\B{-1/2}{2}}^{\ell;\beta/\eps}
 +\|u\|_{\tn2_T\B{1/2}{2}}^{\ell;\beta/\eps}
 +\|(a,u)\|_{L^\infty_T\dot B^{-3/2}_{2,\infty}
                 \cap\tn1_T\dot B^{5/2}_{2,\infty}}^{\ell;|\Omega|\eps}\\
 &+\|(a,u)\|_{\tn\infty_T\B{1/2}{2}\cap L^1_T\B{5/2}{2}}
       ^{m;|\Omega|\eps,\beta/\eps}
 +\|a\|_{\tn2_T\B{1/2}{2}}^{m;|\Omega|\eps,\beta/\eps}\\
 &+\eps\|a\|_{\tn\infty_T\B{3/2}{2}}^{h;\beta/\eps}
 +\eps^{-1}\|a\|_{L^1_T\B{3/2}{2}}^{h;\beta/\eps}
 +\|u\|_{\tn\infty_T\B{1/2}{2}\cap L^1_T\B{5/2}{2}}^{h;\beta/\eps}.
\end{aligned}
\]
For zero initial data the result is immediate. For nonzero data, we use the continuity argument in \cite[proof of Theorem~2.1, Step~3, pp.~25--27]{FW}. For each sufficiently small $0<\delta\le1$, one can choose $\alpha_\delta\ge1$, $\Omega_\delta$, and $c_\delta$ such that, for $|\Omega|\ge\Omega_\delta$ and $0<\eps\le\eps_\delta(\Omega)$,
\begin{equation}\label{eq:external-input}
 \|(a,u)\|_{\mathscr E_{\Omega,\eps}(T)}\le M,\qquad
 \|(a,u)\|_{\mathscr A^{8/3,8}_{\Omega,\eps;\alpha_\delta}(T)}\le C\delta
 \quad(0<T<\infty).
\end{equation}
The auxiliary norm is given in \eqref{eq:Aexpanded}. Choose $\Omega_\delta\ge1$ and $0<c_\delta\le1/2$. Retaining the data restriction in \cite[(5.6), p.~23]{FW}, take $\eps_\delta(\Omega)$ small enough that
\[
 \eps_\delta(\Omega)\|a_0\|_{\B{3/2}{2}}\le\delta,\qquad
 \eps_\delta(\Omega)\le
 \min\{1,c_\delta/|\Omega|,\beta/(2\alpha_\delta)\}.
\]
Then $|\Omega|\eps<\alpha_\delta<\beta/\eps$, as required in \cite[Definition~5.1]{FW}. 

The initial momentum is $(1+\eps a_0)u_0$. Its contribution to the data bound in \cite[Lemma~4.2, p.~12]{FW} contains the product
\[
 \eps\|a_0\|_{\B{3/2}{2}}\|u_0\|_{\dot B^{-3/2}_{2,\infty}}
 \le \delta\|u_0\|_{\dot B^{-3/2}_{2,\infty}}
 \le \|u_0\|_{\dot B^{-3/2}_{2,\infty}} .
\]
The remaining norms in \cite[(5.7), p.~23]{FW} are bounded by \eqref{eq:data}. Thus $C$ in the definition of $M$ can be fixed independently of $\delta$ and $\eps$ to give \eqref{eq:external-input}. The choices are independent of $T$, $N$, and the weight truncation $L$.

Choose $\beta_0$ as in Section \ref{sec:linear} with $\beta_0\ge\beta$. For fixed $\Omega$ and small $\eps$, $|\Omega|\eps<1<\beta_0/\eps$. On $\beta/\eps<2^j\le\beta_0/\eps$, we have
\[
 \|a^\eps\|_{\tn\infty\B{1/2}{2}}^{m;\beta/\eps,\beta_0/\eps}
 \le\beta^{-1}\eps\|a^\eps\|_{\tn\infty\B{3/2}{2}}^{h;\beta/\eps},\qquad
 \|a^\eps\|_{L^1\B{5/2}{2}}^{m;\beta/\eps,\beta_0/\eps}
 \le\beta_0\eps^{-1}\|a^\eps\|_{L^1\B{3/2}{2}}^{h;\beta/\eps}.
\]
\[
 \|a^\eps\|_{\tn2\B{1/2}{2}}^{m;\beta/\eps,\beta_0/\eps}
 \le \beta^{-1}\eps\|a^\eps\|_{\tn2\B{3/2}{2}}^{h;\beta/\eps}
 \le \beta^{-1}\eps
       \bigl(\eps\|a^\eps\|_{\tn\infty\B{3/2}{2}}^{h;\beta/\eps}\bigr)^{1/2}
       \bigl(\eps^{-1}\|a^\eps\|_{L^1\B{3/2}{2}}^{h;\beta/\eps}\bigr)^{1/2}
 \le \beta^{-1}\eps M .
\]
On the same band, $2^{-j}<\eps/\beta$. The preceding density bound and the velocity bound in \eqref{eq:external-input} therefore control $(a,u)$ in $\tn\infty\B{-1/2}{2}$. For the remaining velocity norm, blockwise interpolation gives
\[
 \|u^\eps\|_{\tn2\B{1/2}{2}}^{m;\beta/\eps,\beta_0/\eps}
 \le \frac{\eps}{\beta}
 \bigl(\|u^\eps\|_{\tn\infty\B{1/2}{2}}^{h;\beta/\eps}
       \|u^\eps\|_{L^1\B{5/2}{2}}^{h;\beta/\eps}\bigr)^{1/2}
 \le \frac{\eps}{\beta}M .
\]
Thus the cutoff may be enlarged to $\beta_0$ at the cost of a fixed factor in $M$. Since \eqref{eq:external-input} is uniform in $T$, monotone convergence gives the following bounds on $(0,\infty)$:
\begin{equation}\label{eq:hybrid}
\begin{aligned}
&\nn{(a^\eps,u^\eps)}_{\tn\infty\B{1/2}{2}\cap L^1\B{5/2}{2}}
 ^{m;|\Omega|\eps,\beta_0/\eps}
 +\eps\nn{a^\eps}_{\tn\infty\B{3/2}{2}}^{h;\beta_0/\eps}
+\eps^{-1}\nn{a^\eps}_{L^1\B{3/2}{2}}^{h;\beta_0/\eps}
 +\nn{u^\eps}_{\tn\infty\B{1/2}{2}\cap L^1\B{5/2}{2}}^{h;\beta_0/\eps}
 \le M ,
\end{aligned}
\end{equation}
\begin{equation}\label{eq:lowinput}
\begin{aligned}
&\nn{(a^\eps,u^\eps)}_{L^\infty\dot B^{-3/2}_{2,\infty}
\cap\tn1\dot B^{5/2}_{2,\infty}}^{\ell;|\Omega|\eps}
+\nn{a^\eps}_{\tn2\B{1/2}{2}}^{m;|\Omega|\eps,\beta_0/\eps}
\le M ,
\end{aligned}
\end{equation}
\[
 \|(a^\eps,u^\eps)\|_{\tn\infty\B{-1/2}{2}}^{\ell;\beta_0/\eps}
 +\|u^\eps\|_{\tn2\B{1/2}{2}}^{\ell;\beta_0/\eps}\le M.
\]
\begin{lemma}\label{lem:unweighted}
Under \eqref{eq:external-input}, after increasing $M$, the global solutions of Theorem \ref{thm:FW-global} satisfy the following estimate
\begin{equation}\label{eq:unweighted}
\begin{aligned}
&\nn{(a^\eps,u^\eps)}_{\tn\infty\B{1/2}{2}}
 +\nn{(a^\eps,u^\eps)}_{\tn\infty\B{-1/2}{2}}\\
&\quad+\nn{(a^\eps,u^\eps)}_{\tn2\B{3/2}{2}}
 +\nn{u^\eps}_{\tn2\B{1/2}{2}}
 +\eps\nn{a^\eps}_{\tn\infty\B{3/2}{2}}\le M ,
\end{aligned}
\end{equation}
with $M$ independent of sufficiently small $\eps$. 

\end{lemma}
\begin{proof}
For $2^j\le|\Omega|\eps$, H\"older's inequality in time and \eqref{eq:lowinput} give
\begin{equation}\label{eq:lowexplicit}
\begin{aligned}
 2^{3j/2}\|\De_j a^\eps\|_{L^2L^2}
 &\le 2^j
 (2^{-3j/2}\|\De_j a^\eps\|_{L^\infty L^2})^{1/2}
 (2^{5j/2}\|\De_j a^\eps\|_{L^1L^2})^{1/2}
 \le M2^j.
\end{aligned}
\end{equation}
The same estimate holds for $u$. Summing \eqref{eq:lowexplicit} uses $\sum_{2^j\le\lambda}2^j\le C\lambda$. For the supremum norms, \eqref{eq:lowinput} instead gives the sums $\sum_{2^j\le\lambda}2^{2j}$ and $\sum_{2^j\le\lambda}2^{3j}$, with $\lambda=|\Omega|\eps$. Thus
\[
 \begin{aligned}
 \|(a^\eps,u^\eps)\|_{\tn2\B{3/2}{2}}^{\ell;|\Omega|\eps}
 &\le CM|\Omega|\eps,\\
 \|(a^\eps,u^\eps)\|_{\tn\infty\B{1/2}{2}}^{\ell;|\Omega|\eps}
 +\eps\|a^\eps\|_{\tn\infty\B{3/2}{2}}^{\ell;|\Omega|\eps}
 &\le CM\bigl((|\Omega|\eps)^2+\eps(|\Omega|\eps)^3\bigr).
 \end{aligned}
\]
On middle frequencies, \eqref{eq:CLinterpolation} and \eqref{eq:hybrid} give
\[
 \|(a^\eps,u^\eps)\|_{\tn2\B{3/2}{2}}^{m;|\Omega|\eps,\beta_0/\eps}
 \le \bigl(\|(a^\eps,u^\eps)\|_{\tn\infty\B{1/2}{2}}^{m;|\Omega|\eps,\beta_0/\eps}
       \|(a^\eps,u^\eps)\|_{L^1\B{5/2}{2}}^{m;|\Omega|\eps,\beta_0/\eps}\bigr)^{1/2}
 \le M.
\]
Since $\eps2^j\le\beta_0$ on this band, we obtain
\[
\eps
\|a^\eps\|_{\widetilde L^\infty\dot B^{3/2}_{2,1}}^{m;|\Omega|\eps,\beta_0/\eps}
\le \beta_0\|a^\eps\|_{\widetilde L^\infty\dot B^{1/2}_{2,1}}^{m;|\Omega|\eps,\beta_0/\eps}
\le \beta_0 M.
\]
At high frequencies, \eqref{eq:CLinterpolation} and \eqref{eq:hybrid} give
\[
 \begin{aligned}
 \|u^\eps\|_{\widetilde L^2\dot B^{3/2}_{2,1}}^{h;\beta_0/\eps}
 &\le\bigl(\|u^\eps\|_{\widetilde L^\infty\dot B^{1/2}_{2,1}}^{h;\beta_0/\eps}
 \|u^\eps\|_{L^1\dot B^{5/2}_{2,1}}^{h;\beta_0/\eps}\bigr)^{1/2}\le M,\\
 \|a^\eps\|_{\tn2\B{3/2}{2}}^{h;\beta_0/\eps}
 &\le\bigl(\eps\|a^\eps\|_{\tn\infty\B{3/2}{2}}^{h;\beta_0/\eps}
 \eps^{-1}\|a^\eps\|_{L^1\B{3/2}{2}}^{h;\beta_0/\eps}\bigr)^{1/2}\le M.
 \end{aligned}
 \]
Since $2^{-j}<\eps/\beta_0$ at high frequencies, the preceding bounds and \eqref{eq:hybrid} give
\[
 \begin{aligned}
 \|a^\eps\|_{\tn\infty\B{1/2}{2}}^{h;\beta_0/\eps}
 &\le\beta_0^{-1}\eps\|a^\eps\|_{\tn\infty\B{3/2}{2}}^{h;\beta_0/\eps}
 \le \beta_0^{-1} M,\\
 \|(a^\eps,u^\eps)\|_{\tn\infty\B{-1/2}{2}}^{h;\beta_0/\eps}
 &\le \beta_0^{-1}\eps\|(a^\eps,u^\eps)\|_{\tn\infty\B{1/2}{2}}^{h;\beta_0/\eps}
 \le \beta_0^{-1}\eps M,\\
 \|u^\eps\|_{\tn2\B{1/2}{2}}^{h;\beta_0/\eps}
 &\le \beta_0^{-1}\eps\|u^\eps\|_{\tn2\B{3/2}{2}}^{h;\beta_0/\eps}
 \le \beta_0^{-1}\eps M.
 \end{aligned}
\]
Below $\beta_0/\eps$, the $\tn\infty\B{-1/2}{2}$ bound for $(a,u)$ and the $\tn2\B{1/2}{2}$ bound for $u$ were established just before the lemma. Combining them with the preceding three frequency estimates proves \eqref{eq:unweighted}, since $\eps\le1$ and $|\Omega|\eps\le1$.
\end{proof}

With the weight from \eqref{eq:weighteddata}, define
\begin{equation}\label{eq:X}
\begin{aligned}
X^\om_\eps={}&
\nn{(a^\eps,u^\eps)}_{\tn\infty\Bw{1/2}{2}\cap L^1\Bw{5/2}{2}}
 ^{m;|\Omega|\eps,\beta_0/\eps}+\eps\nn{a^\eps}_{\tn\infty\Bw{3/2}{2}}^{h;\beta_0/\eps}
 \\
&+\eps^{-1}\nn{a^\eps}_{L^1\Bw{3/2}{2}}^{h;\beta_0/\eps}+\nn{u^\eps}_{\tn\infty\Bw{1/2}{2}\cap L^1\Bw{5/2}{2}}^{h;\beta_0/\eps}.
\end{aligned}
\end{equation}

Restricting the time norms to $(0,T)$ defines $X_\eps^\om(T)$.

On $(0,T)$, omit the superscript $\eps$ and fix
\[
 J_\eps=\left\lceil\log_2(\beta_0/\eps)\right\rceil+N_0+2,
 \qquad N_0=10,
\]
where $N_0$ is the overlap bound in Appendix \ref{sec:nonlinear}. Thus
\[
 2^{N_0+2}\beta_0\le\eps2^{J_\eps}
 <2^{N_0+3}\beta_0.
\]
The cutoff supports in Appendix \ref{sec:analytic-tools} give
$\De_j(I-\Sl_{J_\eps})\ne0\Rightarrow j\ge J_\eps-1$.
Hence, every neighboring index $|k-j|\le N_0$ satisfies
$2^k\ge2^{J_\eps-1-N_0}\ge2\beta_0/\eps$.
Thus, all neighboring blocks lie in the high-frequency range, with a fixed change in the constants.

\begin{lemma}\label{prop:nonlinear-sources}
Assume $\|\eps a^\eps\|_{L^\infty_{t,x}}\le r_0$, and let $\mathcal N_\om(T)$ be the sum of the source terms appearing in Lemmas \ref{lem:middle} and \ref{lem:high-full}:
\begin{equation}\label{eq:nonlinearquantity}
\begin{aligned}
\mathcal N_\om(T)={}&
\|\diver(a^\eps u^\eps),\mathcal N_\eps[a^\eps,u^\eps]\|_{L^1_T\Bw{1/2}{2}}\\
&+\eps\sum_j\om_j2^{3j/2}
\|[u^\eps\cdot\nabla,\De_j]a^\eps\|_{L^1_TL^2}
+\eps\|a^\eps\diver u^\eps\|_{L^1_T\Bw{3/2}{2}}\\
&+\eps\int_0^T\|\diver u^\eps\|_\infty
\|a^\eps\|_{\Bw{3/2}{2}}\,\dd t.
\end{aligned}
\end{equation}
Then there exists a positive constant $C=C(\mu,P,r_0,\beta_0,\delta_0)$ such that
\begin{equation}\label{eq:nonlinear-master}
\begin{aligned}
\mathcal N_\om(T)\le C\Big(&
 \|(a^\eps,u^\eps)\|_{\tn2_T\B{9/8}{8/3}}
 \|(a^\eps,u^\eps)\|_{\tn2_T\Bw{3/2}{2}}\\
&+\|(I-\Sl_{J_\eps})u^\eps\|_{L^1_T\B{17/8}{8/3}}
 \eps\|a^\eps\|_{\tn\infty_T\Bw{3/2}{2}}\\
&+\eps\|a^\eps\|_{\tn\infty_T\B{9/8}{8/3}}
 \|(I-\Sl_{J_\eps})u^\eps\|_{L^1_T\Bw{5/2}{2}}\Big).
\end{aligned}
\end{equation}
Here $C$ is independent of $\Omega,\eps,T$ and the truncation of $\om$.
\end{lemma}
\begin{proof}
By Bernstein's inequality \eqref{eq:localization} and \eqref{eq:weight}, the cutoff $\Sl_{J_\eps}$ satisfies
\begin{equation}\label{eq:lowderivative}
\begin{aligned}
\eps\|\nabla\Sl_{J_\eps}u^\eps\|_{L^2_TL^\infty}
 &\le C\beta_0\|u^\eps\|_{L^2_TL^\infty},\\
\eps\|\Sl_{J_\eps}u^\eps\|_{\tn2_T\Bw{5/2}{2}}
 &\le C\beta_0\|u^\eps\|_{\tn2_T\Bw{3/2}{2}},\\
\eps\|\Sl_{J_\eps}u^\eps\|_{\tn2_T\B{17/8}{8/3}}
 &\le C\beta_0\|u^\eps\|_{\tn2_T\B{9/8}{8/3}}.
\end{aligned}
\end{equation}
By \eqref{eq:derivprod}, \eqref{eq:pressureweighted} and H\"older's inequality in time,
\[
\begin{aligned}
\|\diver(a^\eps u^\eps)\|_{L^1_T\Bw{1/2}{2}}
&\le C\bigl(\|u^\eps\|_{L^2_TL^\infty}\|a^\eps\|_{\tn2_T\Bw{3/2}{2}}
+\|a^\eps\|_{L^2_TL^\infty}\|u^\eps\|_{\tn2_T\Bw{3/2}{2}}\bigr),\\
\|u\cdot\nabla u^\eps\|_{L^1_T\Bw{1/2}{2}}
&\le C\|u^\eps\|_{L^2_TL^\infty}\|u^\eps\|_{\tn2_T\Bw{3/2}{2}},\\
\bigl\|\eps^{-1}\bigl(\frac{P'(1+\eps a^\eps)}{1+\eps a^\eps}-1\Bigr)\nabla a^\eps\bigr\|_{L^1_T\Bw{1/2}{2}}
&\le C\|a^\eps\|_{L^2_TL^\infty}\|a^\eps\|_{\tn2_T\Bw{3/2}{2}}.
\end{aligned}
\]
Combining the three bounds and applying the embedding $\dot B^{9/8}_{8/3,1}\hookrightarrow L^\infty$ by \eqref{eq:embeddings}, we obtain
\begin{equation}\label{eq:firstnonlin}
\begin{aligned}
&\nn{\diver(a^\eps u^\eps),u^\eps\cdot\nabla u^\eps,
       \eps^{-1}\left(\frac{P'(1+\eps a^\eps)}{1+\eps a^\eps}-1\right)\nabla a^\eps}_{L^1_T\Bw{1/2}{2}}\\
&\qquad\le C\|(a^\eps,u^\eps)\|_{\tn2_T\B{9/8}{8/3}}
                  \|(a^\eps,u^\eps)\|_{\tn2_T\Bw{3/2}{2}}.
\end{aligned}
\end{equation}
Lemma \ref{lem:comm} and \eqref{eq:positiveprod} give
\begin{equation}\label{eq:transportclosed}
\begin{aligned}
&\eps\sum_j\om_j2^{3j/2}\|[u^\eps\cdot\nabla,\De_j]a^\eps\|_{L^1_TL^2}
+\eps\|a^\eps\diver u^\eps\|_{L^1_T\Bw{3/2}{2}}
+\eps\int_0^T\|\diver u^\eps\|_\infty\|a^\eps\|_{\Bw{3/2}{2}}\dd t\\
&\qquad\le
 C\eps\int_0^T
 \left(\|\nabla u^\eps\|_\infty\|a^\eps\|_{\Bw{3/2}{2}}
       +\|a^\eps\|_\infty\|u^\eps\|_{\Bw{5/2}{2}}\right)\dd t.
\end{aligned}
\end{equation}
Split $u^\eps=\Sl_{J_\eps}u^\eps+(I-\Sl_{J_\eps})u^\eps$ in \eqref{eq:transportclosed}. For the first part, \eqref{eq:lowderivative}, \eqref{eq:embeddings} and H\"older's inequality give
\[
 \begin{aligned}
 &\eps\int_0^T\!\left(\|\nabla\Sl_{J_\eps}u^\eps\|_\infty\|a^\eps\|_{\Bw{3/2}{2}}
 +\|a^\eps\|_\infty\|\Sl_{J_\eps}u^\eps\|_{\Bw{5/2}{2}}\right)\dd t\\
 &\qquad\le C\|(a^\eps,u^\eps)\|_{\tn2_T\B{9/8}{8/3}}\|(a^\eps,u^\eps)\|_{\tn2_T\Bw{3/2}{2}}.
 \end{aligned}
\]
For the second part, $\B{17/8}{8/3}\hookrightarrow\dot W^{1,\infty}$ by \eqref{eq:localization}--\eqref{eq:embeddings}. H\"older's inequality in time  gives the last two terms of \eqref{eq:nonlinear-master}.\\
For the term $\frac{\eps a^\eps}{1+\eps a^\eps}\LL u$, \eqref{eq:compositionnew} gives, with $r=2,\infty$,
\begin{equation}\label{eq:viscosity-composition}
\begin{aligned}
\left\|\frac{\eps a^\eps}{1+\eps a^\eps}\right\|_{\tn r_T\B{9/8}{8/3}}
 \le C\eps\|a^\eps\|_{\tn r_T\B{9/8}{8/3}},\qquad
\left\|\frac{\eps a^\eps}{1+\eps a^\eps}\right\|_{\tn r_T\Bw{3/2}{2}}
 \le C\eps\|a^\eps\|_{\tn r_T\Bw{3/2}{2}}.
\end{aligned}
\end{equation}
Insert \eqref{eq:viscosity-composition} into \eqref{eq:viscprod}, take time exponents $(2,2)$, and use \eqref{eq:lowderivative}. We obtain
\[
\left\|\frac{\eps a^\eps}{1+\eps a^\eps}\LL\Sl_{J_\eps}u^\eps\right\|_{L^1_T\Bw{1/2}{2}}
\le C\|(a^\eps,u^\eps)\|_{\tn2_T\B{9/8}{8/3}}
                      \|(a^\eps,u^\eps)\|_{\tn2_T\Bw{3/2}{2}}.
\]
Above the cutoff, \eqref{eq:viscosity-composition} and \eqref{eq:viscprod}, with time exponents $(\infty,1)$, give
\begin{equation}\label{eq:viscclosed}
\begin{aligned}
\left\|\frac{\eps a^\eps}{1+\eps a^\eps}\LL(I-\Sl_{J_\eps})u^\eps\right\|_{L^1_T\Bw{1/2}{2}}
&\quad\le C\eps\|a^\eps\|_{\tn\infty_T\B{9/8}{8/3}}
              \|(I-\Sl_{J_\eps})u^\eps\|_{L^1_T\Bw{5/2}{2}}\\
&\qquad+C\eps\|a^\eps\|_{\tn\infty_T\Bw{3/2}{2}}
              \|(I-\Sl_{J_\eps})u^\eps\|_{L^1_T\B{17/8}{8/3}}.
\end{aligned}
\end{equation}
Inserting \eqref{eq:firstnonlin}, the bounds for \eqref{eq:transportclosed}, and the two viscosity estimates into \eqref{eq:nonlinearquantity} proves \eqref{eq:nonlinear-master}.
\end{proof}

Let $|\Omega|\eps\le1\le\alpha$ with $|\Omega|\eps<\alpha<\beta/\eps$. For $(q,r)=(8/3,8)$, the auxiliary norm of \cite[Definition~5.1]{FW} is, with time norms over $(0,T)$,
\begin{equation}\label{eq:Aexpanded}
\begin{aligned}
\|(a,u)\|_{\mathscr A^{8/3,8}_{\Omega,\eps;\alpha}(T)}={}&
 \|(a,u)\|_{\tn{8/7}\dot B^{13/8}_{8/3,\infty}}^{\ell;|\Omega|\eps}
 +\|(a,u)\|_{\tn8\dot B^{-11/8}_{8/3,\infty}}^{\ell;\beta/\eps}\\
 &+\|(a,u)\|_{\tn8\B{3/8}{8/3}}^{m;|\Omega|\eps,\alpha}
 +\|(a,u)\|_{\tn\infty\B{1/8}{8/3}\cap L^1\B{17/8}{8/3}}^{m;\alpha,\beta/\eps}\\
 &+\eps\|a\|_{\tn\infty\B{9/8}{8/3}}^{h;\beta/\eps}
  +\eps^{-1}\|a\|_{L^1\B{9/8}{8/3}}^{h;\beta/\eps}
  +\|u\|_{\tn\infty\B{1/8}{8/3}\cap L^1\B{17/8}{8/3}}^{h;\beta/\eps}.
\end{aligned}
\end{equation}
\begin{lemma}\label{lem:auxiliary}
Assume \eqref{eq:hybrid}, \eqref{eq:lowinput} and \eqref{eq:unweighted}. Suppose also that the dyadic blocks retained by $I-\Sl_{J_\eps}$, together with their neighbours, lie above $\alpha$. Then
\begin{equation}\label{eq:auxiliary-small}
\begin{aligned}
&\|(a^\eps,u^\eps)\|_{\tn2_T\B{9/8}{8/3}}
 +\eps\|a^\eps\|_{\tn\infty_T\B{9/8}{8/3}}
 +\|(I-\Sl_{J_\eps})u^\eps\|_{L^1_T\B{17/8}{8/3}}\\
&\qquad\le C\bigl(\|(a^\eps,u^\eps)\|_{\mathscr A^{8/3,8}_{\Omega,\eps;\alpha}(T)}+\|(a^\eps,u^\eps)\|_{\mathscr A^{8/3,8}_{\Omega,\eps;\alpha}(T)}^{4/7}M^{3/7}
                      +\eps\alpha M\bigr),
\end{aligned}
\end{equation}
and
\begin{equation}\label{eq:conversion}
\begin{aligned}
&\|(a^\eps,u^\eps)\|_{\tn2_T\Bw{3/2}{2}}
 +\eps\|a^\eps\|_{\tn\infty_T\Bw{3/2}{2}}
 +\|(I-\Sl_{J_\eps})u^\eps\|_{L^1_T\Bw{5/2}{2}}\\
&\qquad\le C\bigl(X_\eps^\om(T)+M\bigr).
\end{aligned}
\end{equation}
The constants are independent of $\eps,T,\alpha,\Omega$ and of the truncation of $\om$.
\end{lemma}
\begin{proof}
For $2^j\le|\Omega|\eps$, H\"older's inequality and \eqref{eq:Aexpanded} give
\[
 \begin{aligned}
 2^{j/8}\|(a_j^\eps,u_j^\eps)\|_{L^2L^{8/3}}
 &\le
 \bigl(2^{13j/8}\|(a_j^\eps,u_j^\eps)\|_{L^{8/7}L^{8/3}}\bigr)^{1/2}
 \bigl(2^{-11j/8}\|(a_j^\eps,u_j^\eps)\|_{L^8L^{8/3}}\bigr)^{1/2}\\
 &\le\|(a^\eps,u^\eps)\|_{\mathscr A^{8/3,8}_{\Omega,\eps;\alpha}(T)},\\
 \sum_{2^j\le|\Omega|\eps}2^{9j/8}\|(a_j^\eps,u_j^\eps)\|_{L^2L^{8/3}}
 &\le C|\Omega|\eps\|(a^\eps,u^\eps)\|_{\mathscr A^{8/3,8}_{\Omega,\eps;\alpha}(T)}\le C\|(a^\eps,u^\eps)\|_{\mathscr A^{8/3,8}_{\Omega,\eps;\alpha}(T)}.
 \end{aligned}
\]
On $|\Omega|\eps<2^j\le\beta/\eps$, \eqref{eq:Aexpanded} controls the first norm below directly and the second by interpolation. The third follows from Bernstein's inequality \eqref{eq:localization} and \eqref{eq:hybrid}:
\[
 \begin{aligned}
 &\|(a^\eps,u^\eps)\|_{\tn8\B{3/8}{8/3}}^{m;|\Omega|\eps,\alpha}
 \le \|(a^\eps,u^\eps)\|_{\mathscr A^{8/3,8}_{\Omega,\eps;\alpha}(T)},\\
 &\|(a^\eps,u^\eps)\|_{\tn8\B{3/8}{8/3}}^{m;\alpha,\beta/\eps}
 \le\bigl(\|(a^\eps,u^\eps)\|_{\tn\infty\B{1/8}{8/3}}^{m;\alpha,\beta/\eps}\bigr)^{7/8}
      \bigl(\|(a^\eps,u^\eps)\|_{L^1\B{17/8}{8/3}}^{m;\alpha,\beta/\eps}\bigr)^{1/8}
 \le \|(a^\eps,u^\eps)\|_{\mathscr A^{8/3,8}_{\Omega,\eps;\alpha}(T)},\\
 &\|(a^\eps,u^\eps)\|_{L^1\B{17/8}{8/3}}^{m;|\Omega|\eps,\beta/\eps}
 \le C\|(a^\eps,u^\eps)\|_{L^1\B{5/2}{2}}^{m;|\Omega|\eps,\beta/\eps}\le CM.
 \end{aligned}
\]
Then interpolation \eqref{eq:CLinterpolation} gives
\[
 \begin{aligned}
 \|(a^\eps,u^\eps)\|_{\tn2\B{9/8}{8/3}}^{m;|\Omega|\eps,\beta/\eps}
 &\le C\bigl(\|(a^\eps,u^\eps)\|_{\tn8\B{3/8}{8/3}}^{m;|\Omega|\eps,\beta/\eps}\bigr)^{4/7}
        \bigl(\|(a^\eps,u^\eps)\|_{L^1\B{17/8}{8/3}}^{m;|\Omega|\eps,\beta/\eps}\bigr)^{3/7}\\
 &\le C\|(a^\eps,u^\eps)\|_{\mathscr A^{8/3,8}_{\Omega,\eps;\alpha}(T)}^{4/7}M^{3/7}.
 \end{aligned}
\]
For $2^j>\beta/\eps$, applying \eqref{eq:CLinterpolation} to the last three terms of \eqref{eq:Aexpanded} gives
\[
 \begin{aligned}
 \|a^\eps\|_{\tn2\B{9/8}{8/3}}^{h;\beta/\eps}
 &\le\bigl(\eps\|a^\eps\|_{\tn\infty\B{9/8}{8/3}}^{h;\beta/\eps}
          \eps^{-1}\|a^\eps\|_{L^1\B{9/8}{8/3}}^{h;\beta/\eps}\bigr)^{1/2}
   \le\|(a^\eps,u^\eps)\|_{\mathscr A^{8/3,8}_{\Omega,\eps;\alpha}(T)},\\
 \|u^\eps\|_{\tn2\B{9/8}{8/3}}^{h;\beta/\eps}
 &\le\bigl(\|u^\eps\|_{\tn\infty\B{1/8}{8/3}}^{h;\beta/\eps}
           \|u^\eps\|_{L^1\B{17/8}{8/3}}^{h;\beta/\eps}\bigr)^{1/2}\le\|(a^\eps,u^\eps)\|_{\mathscr A^{8/3,8}_{\Omega,\eps;\alpha}(T)}.
 \end{aligned}
\]
For the density supremum norm, Bernstein's inequality \eqref{eq:localization} and $\eps2^j\le\beta$ on the middle band give
\[
 \begin{aligned}
 \eps\|a^\eps\|_{\tn\infty\B{9/8}{8/3}}^{\ell;\alpha}
 &\le C\eps\alpha\|a^\eps\|_{\tn\infty\B{1/2}{2}}\le C\eps\alpha M,\\
 \eps\|a^\eps\|_{\tn\infty\B{9/8}{8/3}}^{h;\alpha}
 &\le\beta\|a^\eps\|_{\tn\infty\B{1/8}{8/3}}^{m;\alpha,\beta/\eps}
      +\eps\|a^\eps\|_{\tn\infty\B{9/8}{8/3}}^{h;\beta/\eps}
 \le C\|(a^\eps,u^\eps)\|_{\mathscr A^{8/3,8}_{\Omega,\eps;\alpha}(T)}.
 \end{aligned}
\]
All blocks retained by $I-\Sl_{J_\eps}$ lie above $\alpha$, so \eqref{eq:Aexpanded} also gives
\[
 \|(I-\Sl_{J_\eps})u^\eps\|_{L^1_T\B{17/8}{8/3}}\le C\|(a^\eps,u^\eps)\|_{\mathscr A^{8/3,8}_{\Omega,\eps;\alpha}(T)}.
\]
This proves \eqref{eq:auxiliary-small}.

For \eqref{eq:conversion}, \eqref{eq:unweighted} bounds the very low frequencies by $M$, since $|\Omega|\eps\le1$ and \eqref{eq:weight} gives $\om_j=1$ there. Applying \eqref{eq:CLinterpolation} to \eqref{eq:X} gives, 
\[
 \begin{aligned}
 \|(a^\eps,u^\eps)\|_{\widetilde L^2_T\dot B^{3/2}_{2,1}(\omega)}
 ^{m;|\Omega|\eps,\beta_0/\eps}
 \le
 \bigl(\|(a^\eps,u^\eps)\|_{\widetilde L^\infty_T\dot B^{1/2}_{2,1}(\omega)}^{m;|\Omega|\eps,\beta_0/\eps}\,
 \|(a^\eps,u^\eps)\|_{L^1_T\dot B^{5/2}_{2,1}(\omega)}^{m;|\Omega|\eps,\beta_0/\eps}
\bigr)^{1/2}
\le X^\omega_\eps(T),
\end{aligned}
\]

\[
 \begin{aligned}
 \|u^\eps\|_{\widetilde L^2_T\dot B^{3/2}_{2,1}(\omega)}^{h;\beta_0/\eps}
 \le
 \bigl(\|u^\eps\|_{\widetilde L^\infty_T\dot B^{1/2}_{2,1}(\omega)}^{h;\beta_0/\eps}\,
 \|u^\eps\|_{L^1_T\dot B^{5/2}_{2,1}(\omega)}^{h;\beta_0/\eps}\bigr)^{1/2}
 \le X^\omega_\eps(T),
 \end{aligned}
\]

\[
 \|a^\eps\|_{\tn2_T\Bw{3/2}{2}}^{h;\beta_0/\eps}
 \le\bigl(\eps\|a^\eps\|_{\tn\infty_T\Bw{3/2}{2}}^{h;\beta_0/\eps}
          \eps^{-1}\|a^\eps\|_{L^1_T\Bw{3/2}{2}}^{h;\beta_0/\eps}\bigr)^{1/2}
 \le X_\eps^\om(T).
\]
For the remaining terms, use $\eps2^j\le\beta_0$ on the middle band and \eqref{eq:X}, with \eqref{eq:weight} for neighboring blocks.
\end{proof}

\begin{proposition}\label{hyp:weighted}
Let $\om$ be the weight chosen in \eqref{eq:weighteddata}. There is a rotation threshold such that, for each fixed $|\Omega|$ above it, one can find $\eps_*>0$ for which
\begin{equation}\label{eq:H}
 \sup_{0<\eps\le\eps_*}X_\eps^\om\le M_\om.
\end{equation}
\end{proposition}
\begin{proof}
The pair $(q,r)=(8/3,8)$ satisfies the conditions at the start of \cite[proof of Theorem~2.1, p.~23]{FW}: $1/q+1/r=1/2$, $2/r=1/4\le 3/q-1/2=5/8$, and $-9/8\le-3/2+4/r=-1<9/8$. By \eqref{eq:external-input}, for sufficiently small $\delta$ we may choose $\alpha_\delta$, $\Omega_\delta$ and $\eps_\delta(\Omega)$ so that
\[
\|(a,u)\|_{\mathscr E_{\Omega,\eps}(T)}\le M,\qquad
\|(a,u)\|_{\mathscr A^{8/3,8}_{\Omega,\eps;\alpha_\delta}(T)}\le C\delta.
\]
The density supremum estimate in the proof of Lemma \ref{lem:auxiliary}, with $\alpha=\alpha_\delta$, gives
\begin{equation}\label{eq:density estimate}
\begin{aligned}
 \eps\|a^\eps\|_{\tn\infty_T\B{9/8}{8/3}}
 \le C\bigl(\delta+\eps\alpha_\delta M\bigr),
\end{aligned}
\end{equation}
while \eqref{eq:auxiliary-small} and \eqref{eq:external-input} give
\begin{equation}\label{eq:smallcoefficient}
\begin{aligned}
 &\|(a^\eps,u^\eps)\|_{\tn2_T\B{9/8}{8/3}}+\eps\|a^\eps\|_{\tn\infty_T\B{9/8}{8/3}}+\|(I-  \Sl_{J_\eps})u^\eps\|_{L^1_T\B{17/8}{8/3}}
 \le C\left(\delta+\delta^{4/7}M^{3/7}+\eps\alpha_\delta M\right).
\end{aligned}
\end{equation}
The choice of $J_\eps$ and $\alpha_\delta<\beta/\eps\le\beta_0/\eps$ ensure the support restriction in Lemma \ref{lem:auxiliary}.

Choose $C_1\ge1$ large enough to absorb the constants in the estimates obtained by substituting \eqref{eq:nonlinear-master}, \eqref{eq:conversion} and \eqref{eq:smallcoefficient} into \eqref{eq:linearweighted}. It is independent of $\Omega,\eps,L,T,N$. Fix $C_1$ before choosing $\delta$. Let $C$ dominate the constants in both \eqref{eq:density estimate} and \eqref{eq:smallcoefficient}, and let $C_2$ be the embedding constant for $\B{9/8}{8/3}\hookrightarrow L^\infty$. Then we choose $\delta$ such that
\[
 C_1(\delta+\delta^{4/7}M^{3/7})\le1/4,
 \qquad C_2C\delta<r_0/2,
\]
together with the smallness conditions on $\delta$ in \cite[proof of Theorem~2.1, Step~3, p.~26]{FW}. Since $M$ is already fixed, $\delta+\delta^{4/7}M^{3/7}\to0$ as $\delta\downarrow0$, so these conditions are compatible. Choose $\alpha_\delta,\Omega_\delta$ from \eqref{eq:external-input}. For each fixed $|\Omega|\ge\Omega_\delta$, choose $0<\eps_*(\Omega)\le\eps_\delta(\Omega)$ small enough that
\[
\begin{gathered}
|\Omega|\eps\le c_\delta,\qquad |\Omega|\eps^2\le1,\\
C_1\eps\alpha_\delta M\le1/4,\qquad
C_2C\eps\alpha_\delta M<r_0/2.
\end{gathered}
\]
By \eqref{eq:density estimate}, we see that
\begin{equation}\label{eq:positivity-prior}
 \|\eps a^\eps\|_{L^\infty_{t,x}}
 \le C_2\eps\|a^\eps\|_{\tn\infty\B{9/8}{8/3}}
 \le C_2C(\delta+\eps\alpha_\delta M)\le r_0.
\end{equation}
We also require $\eps_*\|a_0\|_\infty\le r_0$ for local existence. The order of choice is $M$, $\delta$, $\alpha_\delta,\Omega_\delta$, then $\eps_*(\Omega)$.
Fix these parameters, $T<\infty$ and the truncated weight $\om^{(L)}$. By \eqref{eq:X}, \eqref{eq:hybrid} and $\om_j^{(L)}\le L$,
\[
 X^{\om^{(L)}}_\eps(T)\le LM<\infty.
\]
By \eqref{eq:FW-solution-class}, $u\in L^1_T\B{5/2}{2}$, so Bernstein's inequality gives $\nabla u\in L^1_TL^\infty$. Also $u\in L^2_TL^\infty$ by \eqref{eq:unweighted} and \eqref{eq:embeddings}. Thus $u\in L^1(0,T;W^{1,\infty})$; only finiteness is needed here.

For $f=-\diver(a^\eps u^\eps)$ and $g=-\mathcal N_\eps[a^\eps,u^\eps]$, \eqref{eq:nonlinear-master} with unit weight gives $(f_j,g_j)\in L^1_TL^2$ for each $j$: its factors are finite by \eqref{eq:conversion}, \eqref{eq:smallcoefficient} and $X^1_\eps(T)\le M$. Since $(a_j^\eps,u_j^\eps)\in L^\infty_TL^2$ by \eqref{eq:unweighted}, Bernstein's inequality in the localized equations \eqref{eq:linear-system} yields
\[
 (\partial_t a_j^\eps,\partial_t u_j^\eps)\in L^1(0,T;L^2).
\]
The dyadic $L^2$ tests in Lemma \ref{lem:high-full} are therefore valid for this solution: the block norms are absolutely continuous, and $u^\eps\in L^1_TW^{1,\infty}$ justifies the transport integration by parts. No uniform bound on the block time derivatives is used.

Multiply \eqref{eq:middle-block} and \eqref{eq:highblock} by $\om_j^{(L)}2^{j/2}$ and sum over their respective frequency ranges. With $f=-\diver(a^\eps u^\eps)$ and $g=-\mathcal N_\eps[a^\eps,u^\eps]$, use
\[
 f_j+u^\eps\cdot\nabla a_j^\eps=[u^\eps\cdot\nabla,\De_j]a^\eps-\De_j(a^\eps\diver u^\eps)
\]
to obtain
\begin{equation}\label{eq:linearweighted}
 X^{\om^{(L)}}_\eps(T)
 \le C\bigl(\|a_0,u_0\|_{\Bw{1/2}{2}}+\|a_0\|_{\Bw{3/2}{2}}\bigr)
       +C\mathcal N_{\om^{(L)}}(T).
\end{equation}
The initial terms are finite by \eqref{eq:weighteddata}.
Inserting \eqref{eq:nonlinear-master}, \eqref{eq:conversion} and \eqref{eq:smallcoefficient} into \eqref{eq:linearweighted} gives
\begin{equation}\label{eq:desired}
\begin{aligned}
 X^{\om^{(L)}}_\eps(T)
 &\le C\bigl(\|a_0,u_0\|_{\Bw{1/2}{2}}+\|a_0\|_{\Bw{3/2}{2}}\bigr)\\
 &\quad+C_1\bigl(\delta+\delta^{4/7}M^{3/7}
                         +\eps\alpha_\delta M\bigr)
       \bigl(X^{\om^{(L)}}_\eps(T)+M\bigr).
\end{aligned}
\end{equation}
The choices of $\delta$ and $\eps_*(\Omega)$ satisfy
\[
 C_1\bigl(\delta+\delta^{4/7}M^{3/7}
                  +\eps\alpha_\delta M\bigr)
 \le\tfrac14+\tfrac14=\tfrac12.
\]
Absorbing $X^{\om^{(L)}}_\eps(T)/2$ in \eqref{eq:desired} gives
\[
X^{\om^{(L)}}_\eps(T)\le 2C\bigl(\|a_0,u_0\|_{\Bw{1/2}{2}}+\|a_0\|_{\Bw{3/2}{2}}\bigr)+M.
\]
The bound is uniform in $L,T,\eps$. Monotone convergence as $L\to\infty$ and then $T\to\infty$ proves \eqref{eq:H}.

\end{proof}

\subsection{Estimates for the incompressible solution}

We propagate the same weight for $v$ and establish the negative-order bounds needed at low frequencies.

\begin{proposition}\label{prop:incomp}
Denote by $\Theta$ the threshold in
\cite[Theorem 1.4]{IT}, with the numbering of the author preprint.
If
\begin{equation}\label{eq:IT-threshold}
 |\Omega|>\mu\Theta(\mu^{-1}\Pp u_0),
\end{equation}
then \eqref{eq:ins} admits a unique global mild solution
\begin{equation}\label{eq:IT-class}
 v\in C([0,\infty);\dot H^{1/2})
 \cap L^4(0,\infty;\dot H^{1/2}_3),
\end{equation}
which satisfies
\begin{equation}\label{eq:v}
 v\in\tn\infty\B{1/2}{2}
 \cap L^1\B{5/2}{2}
 \cap L^\infty L^2
 \cap L^2\dot H^1.
\end{equation}
Moreover, for a positive constant $C=C(\mu)$,
\begin{equation}\label{eq:v-negative}
\begin{aligned}
 &\|v\|_{\tn\infty\B{-1/2}{2}}+\|v\|_{L^1\B{3/2}{2}}+\|v\|_{\tn2\B{1/2}{2}}
 \le V,\\
 &V=C\|\Pp u_0\|_{\B{-1/2}{2}}\exp\left(C\|v\|_{\tn2\B{3/2}{2}}^2\right),
\end{aligned}
\end{equation}
and
\begin{equation}\label{eq:v-weight-new}
\begin{aligned}
 &\|v\|_{\tn\infty\Bw{1/2}{2}}+\|v\|_{L^1\Bw{5/2}{2}}
 \le V_\om,\\
 &V_\om:=C\|\Pp u_0\|_{\Bw{1/2}{2}}\exp\left(C\|v\|_{L^4L^6}^4\right).
\end{aligned}
\end{equation}
All time norms are over $(0,\infty)$.
\end{proposition}

\begin{proof}
By \eqref{eq:data}, $\Pp u_0\in
L^2\cap\B{-1/2}{2}\cap\B{1/2}{2}$, and
$\B{1/2}{2}\hookrightarrow\dot H^{1/2}$.
For viscosity one and divergence-free $w_0\in\dot H^{1/2}$,
\cite[Theorem 1.4]{IT} gives a unique global mild solution
whenever $|\widetilde\Omega|>\Theta(w_0)$. Its solution class is
\begin{equation}\label{eq:IT-original-class}
 C([0,\infty);\dot H^{1/2})
 \cap L^4(0,\infty;\dot H^{1/2}_3).
\end{equation}
To apply this result with viscosity $\mu$, set
\[
 \tau=\mu t,\qquad
 w(\tau,x)=\mu^{-1}v(\tau/\mu,x),
 \qquad \widetilde\Omega=\Omega/\mu,
\]
where $w_0=\mu^{-1}\Pp u_0$. Substitution into \eqref{eq:ins}
gives
\[
 \partial_\tau w-\Delta w
 +\widetilde\Omega\Pp(e_3\times w)
 =-\Pp(w\cdot\nabla w).
\]
Condition \eqref{eq:IT-threshold} therefore gives
\eqref{eq:IT-class}, with
\[
 \|v\|_{L^4_t\dot H^{1/2}_3}
 =\mu^{3/4}\|w\|_{L^4_\tau\dot H^{1/2}_3},
 \qquad v\in L^4(0,\infty;L^6),
\]
where the last assertion follows from
$\dot H^{1/2}_3\hookrightarrow L^6$.

For the local construction of \cite[Chapter~5]{BCD}, apply
\eqref{eq:stokes-proved} to the Duhamel term with zero initial
data. Interpolation by \eqref{eq:CLinterpolation}, followed by
\eqref{eq:critical-time-full}, gives
\[
\begin{aligned}
\left\|
 \int_0^t S_\Omega(t-s)
 \Pp(f\cdot\nabla g)(s)\,\dd s
 \right\|_{\tn2_T\B{3/2}{2}}
\le C
 \|f\|_{\tn2_T\B{3/2}{2}}
 \|g\|_{\tn2_T\B{3/2}{2}}.
\end{aligned}
\]
On the other hand, integrating the square of
\eqref{eq:stokes-dyadic-decay} gives
\[
\begin{aligned}
\|S_\Omega(\cdot)\Pp u_0\|_{\tn2_T\B{3/2}{2}}
\le C\sum_j
 2^{j/2}\|\De_j\Pp u_0\|_2
 (1-e^{-c\mu2^{2j}T})^{1/2}
\longrightarrow0.
\end{aligned}
\]
Dominated convergence applies by \eqref{eq:data}.
The contraction argument gives a local solution in
\[
 \widetilde C([0,T);\B{1/2}{2})
 \cap L^1(0,T;\B{5/2}{2}).
\]
Indeed, \eqref{eq:critical-time-full} puts the nonlinear
term in $L^1(0,T;\B{1/2}{2})$, and
\eqref{eq:stokes-proved} gives the two time norms. Time continuity follows from the Duhamel formula and strong continuity of $S_\Omega$ on $\B{1/2}{2}$ (by \eqref{eq:stokes-symbol} and summation of the dyadic bounds).
Taking $\theta=1/4$ in \eqref{eq:CLinterpolation} gives $\tn4_T\B1{2}$. The embeddings $\B{1/2}{2}\hookrightarrow\dot H^{1/2}$ and $\B1{2}\hookrightarrow\dot H^{1/2}_3$, together with \eqref{eq:CLorder}, put the local solution in the restriction of \eqref{eq:IT-class} to $(0,T)$.
To identify it with $v$, we use \cite[(3.7)]{IT}:
for two solutions agreeing at the left endpoint of $I$,
\[
\begin{aligned}
\|v_1-v_2\|_{L^4(I;\dot H^{1/2}_3)}
\le C
 \bigl(\|v_1\|_{L^4(I;\dot H^{1/2}_3)}+
 \|v_2\|_{L^4(I;\dot H^{1/2}_3)}\bigr)
 \|v_1-v_2\|_{L^4(I;\dot H^{1/2}_3)}.
\end{aligned}
\]
Absolute continuity makes the coefficient less than one on
sufficiently short intervals. A finite partition then gives
equality on every compact common interval of existence.

We next establish the nonlinear estimate used below. Let
$\vartheta_j=1$ or
$\vartheta_j=\min\{\om_j,L\}$. By H\"older's inequality
and Bernstein's inequality \eqref{eq:localization},
\[
\begin{aligned}
\|\Sl_{k-1}v\,v_k\|_2
\le C\|v\|_6\|v_k\|_3
\le C2^{k/2}\|v\|_6\|v_k\|_2.
\end{aligned}
\]
For the remainder in \eqref{eq:bony}, use
$|k-\ell|\le1$, $j\le\ell+N_0$,
$\|v_k\|_6\le C\|v\|_6$, and
$\|v_\ell\|_3\le C2^{\ell/2}\|v_\ell\|_2$. Thus
\[
\begin{aligned}
\vartheta_j2^{3j/2}
 \|\De_j(v_kv_\ell)\|_2
\le C\|v\|_6\frac{\vartheta_j}{\vartheta_\ell}2^{3(j-\ell)/2}
\vartheta_\ell2^{2\ell}\|v_\ell\|_2.
\end{aligned}
\]
Summing by \eqref{eq:weight-kernels}, then interpolating
as in \eqref{eq:CLinterpolation}, yields
\begin{equation}\label{eq:v-weight-product-new}
\begin{aligned}
\|v\otimes v\|_{\B{3/2}{2}(\vartheta)}
&\le C\|v\|_6
 \|v\|_{\B{2}{2}(\vartheta)}
\\
&\le C\|v\|_6
 \|v\|_{\B{1/2}{2}(\vartheta)}^{1/4}
 \|v\|_{\B{5/2}{2}(\vartheta)}^{3/4}.
\end{aligned}
\end{equation}

For $\vartheta=1$, write
$v\cdot\nabla v=\diver(v\otimes v)$ in \eqref{eq:ins}.
By \eqref{eq:stokes-proved}, \eqref{eq:localization},
\eqref{eq:v-weight-product-new} and Young's inequality,
\[
\begin{aligned}
\|v\|_{\tn\infty_T\B{1/2}{2}}+\|v\|_{L^1_T\B{5/2}{2}}
\le
 C\|\Pp u_0\|_{\B{1/2}{2}}+\frac12\|v\|_{L^1_T\B{5/2}{2}}
+C\int_0^T\|v(t)\|_6^4\|v(t)\|_{\B{1/2}{2}}\,\dd t.
\end{aligned}
\]
Here Young's inequality is applied with a parameter chosen
so that the dissipation term is absorbed. Absorbing that term
and applying Gronwall's inequality gives
\begin{equation}\label{eq:v-global-quant}
\begin{aligned}
 \|v\|_{\tn\infty_T\B{1/2}{2}}+\|v\|_{L^1_T\B{5/2}{2}}
 \le C\|\Pp u_0\|_{\B{1/2}{2}}\exp\left(C\int_0^T\|v(t)\|_6^4\,\dd t\right).
\end{aligned}
\end{equation}
The $L^4L^6$ bound excludes a finite maximal time of
existence in the Besov class. Letting $T\to\infty$ proves
the first two bounds in \eqref{eq:v}.

For completeness, if
\[
 \|v\|_{\tn\infty_{T_*}\B{1/2}{2}}
 +\|v\|_{L^1_{T_*}\B{5/2}{2}}<\infty
\]
for some finite $T_*$, then
\eqref{eq:critical-time-full} implies that the nonlinear
term belongs to $L^1(0,T_*;\B{1/2}{2})$.
Splitting the Duhamel integral at $T_*-h$, semigroup
continuity applies to the first part, while the $L^1$
norm of the remainder tends to zero as $h\downarrow0$.
Hence $v$ has a limit in $\B{1/2}{2}$ at $T_*$, and the
local solution continues.

To prove \eqref{eq:v-negative}, apply \eqref{eq:CLinterpolation} to \eqref{eq:v-global-quant}, obtaining $v\in\tn2\B{3/2}{2}$. On each finite interval, \eqref{eq:critical-negative} and
\[
 \|v\|_{L^2_T\B{1/2}{2}}
 \le T^{1/2}\|v\|_{L^\infty_T\B{1/2}{2}}
\]
yield
\[
\begin{aligned}
 \|v\cdot\nabla v\|_{L^1_T\B{-1/2}{2}}
 \le C\|v\|_{L^2_T\B{3/2}{2}}\|v\|_{L^2_T\B{1/2}{2}}
 \le CT^{1/2}\|v\|_{\tn2_T\B{3/2}{2}}\|v\|_{L^\infty_T\B{1/2}{2}}
 <\infty.
\end{aligned}
\]
Since $\Pp u_0\in\B{-1/2}{2}$, Duhamel's formula and
\eqref{eq:stokes-proved} give
\[
 v\in\tn\infty_T\B{-1/2}{2}
 \cap L^1_T\B{3/2}{2}.
\]
By \eqref{eq:stokes-proved}, \eqref{eq:localization},
\eqref{eq:critical-product} with $s=-1/2$,
\eqref{eq:CLinterpolation} and Young's inequality, we obtain
\[
 \begin{aligned}
 \|v\|_{\tn\infty_T\B{-1/2}{2}}+\|v\|_{L^1_T\B{3/2}{2}}
 &\le C\|\Pp u_0\|_{\B{-1/2}{2}}+C\int_0^T\|v(t)\|_{\B{3/2}{2}}^{3/2}\|v(t)\|_{\B{-1/2}{2}}^{1/2}\,\dd t\\
 &\le C\|\Pp u_0\|_{\B{-1/2}{2}}+\frac12\|v\|_{L^1_T\B{3/2}{2}}+C\int_0^T\|v(t)\|_{\B{3/2}{2}}^2\|v(t)\|_{\B{-1/2}{2}}\,\dd t.
\end{aligned}
\]
Absorbing the second term on the right and applying Gronwall's inequality, we obtain
\[
 \begin{aligned}
 \|v\|_{\tn\infty_T\B{-1/2}{2}}+\|v\|_{L^1_T\B{3/2}{2}}
 \le C\|\Pp u_0\|_{\B{-1/2}{2}}\exp\left(C\int_0^T\|v(t)\|_{\B{3/2}{2}}^2\,\dd t
 \right).
 \end{aligned}
\]
We then let $T\to\infty$ and apply \eqref{eq:CLinterpolation} to obtain \eqref{eq:v-negative}.

Interpolating \eqref{eq:v-global-quant} at $T=\infty$
with \eqref{eq:v-negative} gives
\[
 v\in\tn\infty\B{0}{2}
 \cap\tn2\B{1}{2}
 \hookrightarrow L^\infty L^2\cap L^2\dot H^1.
\]
On $(0,T)$, spatial interpolation
$\|v\|_4\le\|v\|_2^{1/4}\|v\|_6^{3/4}$
and H\"older's inequality in time give
\[
\begin{aligned}
 \|v\otimes v\|_{L^2_TL^2}
 \le\|v\|_{L^4_TL^4}^2
 \le T^{1/8}\|v\|_{L^\infty_TL^2}^{1/2}\|v\|_{L^4_TL^6}^{3/2}
 <\infty.
\end{aligned}
\]
In \eqref{eq:ins}, use
$v\cdot\nabla v=\diver(v\otimes v)$ and the preceding
bound to obtain
$\partial_tv\in L^2(0,T;H^{-1})$, while
$v\in L^2(0,T;H^1)$; here the Sobolev spaces are
inhomogeneous. Time regularization justifies testing
by $v$. The transport term vanishes because
$\diver v=0$, and
\[
 \langle\Pp(e_3\times v),v\rangle
 =\langle e_3\times v,v\rangle=0.
\]
Thus
\[
 \|v(t)\|_2^2
 +2\mu\int_0^t\|\nabla v(s)\|_2^2\,\dd s
 =\|\Pp u_0\|_2^2,
\]
which also gives $v\in C([0,T];L^2)$.

Finally, take $\vartheta=\om^{(L)}$.
Finiteness follows from
\[
 \|v\|_{\tn\infty_T\B{1/2}{2}(\om^{(L)})}
 +\|v\|_{L^1_T\B{5/2}{2}(\om^{(L)})}
 \le L\left(
 \|v\|_{\tn\infty_T\B{1/2}{2}}
 +\|v\|_{L^1_T\B{5/2}{2}}
 \right).
\]
The weighted Stokes estimate, \eqref{eq:v-weight-product-new},
Young's inequality and Gronwall's inequality give
\[
\begin{aligned}
 \|v\|_{\tn\infty_T\B{1/2}{2}(\om^{(L)})}+\|v\|_{L^1_T\B{5/2}{2}(\om^{(L)})}
 \le C\|\Pp u_0\|_{\Bw{1/2}{2}}\exp\left(C\|v\|_{L^4L^6}^4
 \right).
\end{aligned}
\]
The constants are independent of $L$ and $T$.
Monotone convergence as $L\to\infty$ and then
$T\to\infty$ proves \eqref{eq:v-weight-new}.
\end{proof}

\begin{lemma}\label{lem:tails-full}
Assume the bounds of Lemma \ref{lem:unweighted} and Propositions \ref{hyp:weighted} and \ref{prop:incomp}. Increasing $M_\om$ if necessary, take $M_\om\ge M$. Then
\begin{equation}\label{eq:weightedconsequence}
 \|(a^\eps,u^\eps)\|_{\tn\infty\Bw{1/2}{2}}
 +\|(a^\eps,u^\eps)\|_{\tn2\Bw{3/2}{2}}
 +\eps\|a^\eps\|_{\tn\infty\Bw{3/2}{2}}
 \le C M_\om.
\end{equation}
For every integer $N\ge1$ and all $0<\eps\le\eps_*(\Omega)$ from Proposition \ref{hyp:weighted},
\begin{equation}\label{eq:tails}
\begin{aligned}
 \|\Sl_{-N}(a^\eps,u^\eps)\|_{\tn2\B{3/2}{2}}&\le CM2^{-N},\\
 \|(I-\Sl_N)(a^\eps,u^\eps)\|_{\tn2\B{3/2}{2}}&\le CM_\om/\om_N,\\
 \|(I-\Sl_N)u^\eps\|_{L^1\B{5/2}{2}}&\le CM_\om/\om_N.
\end{aligned}
\end{equation}
For every positive integer $K$, one also has
\begin{equation}\label{eq:v-low-linear}
 \|\Sl_{-K} v\|_{\tn\infty\B{1/2}{2}\cap\tn2\B{3/2}{2}}\le C2^{-K} V.
\end{equation}
The projected difference and density satisfy
\begin{equation}\label{eq:z-tail-new}
 \|(I-\Sl_N)(\Pp u^\eps-v)\|_{\tn\infty\B{1/2}{2}\cap\tn2\B{3/2}{2}}
 +\|(I-\Sl_N)(\Pp u^\eps-v)\|_{L^1\B{5/2}{2}}
 \le\frac{C(M_\om+V_\om)}{\om_N}.
\end{equation}
\begin{equation}\label{eq:density-closure}
 \eps\|a^\eps\|_{\tn\infty\B{3/2}{2}}
 \le CM\eps2^N+CM_\om/\om_N.
\end{equation}
\end{lemma}
\begin{proof}
Lemma \ref{lem:auxiliary} and Proposition \ref{hyp:weighted} bound the last two norms in \eqref{eq:weightedconsequence}. For the first norm, \eqref{eq:lowinput} and $\om_j=1$ on $2^j\le|\Omega|\eps\le1$ give
\[
\begin{aligned}
 \sum_{2^j\le|\Omega|\eps}\omega_j2^{j/2}
 \|\dot\Delta_j(a^\eps,u^\eps)\|_{L^\infty L^2}
 \le M\sum_{2^j\le|\Omega|\eps}2^{2j}
 \le CM.
\end{aligned}
\]
On $|\Omega|\eps<2^j\le\beta_0/\eps$ and $2^j>\beta_0/\eps$, by $X_\eps^\om$ and \eqref{eq:H}, we get
\[
\begin{aligned}
 \sum_{|\Omega|\eps<2^j\le\beta_0/\eps}\omega_j2^{j/2}\|(a_j^\eps,u_j^\eps)\|_{L^\infty L^2}
 &\le\|(a^\eps,u^\eps)\|_{\widetilde L^\infty\dot B^{1/2}_{2,1}(\omega)}^{m;|\Omega|\eps,\beta_0/\eps}
 \le M_\omega,\\
 \sum_{2^j>\beta_0/\eps}
 \omega_j2^{j/2}\|u_j^\eps\|_{L^\infty L^2}
 &\le\|u^\eps\|_{\widetilde L^\infty\dot B^{1/2}_{2,1}(\omega)}^{h;\beta_0/\eps}
 \le M_\omega.\\
 \sum_{2^j>\beta_0/\eps}\omega_j2^{j/2}\|a_j^\eps\|_{L^\infty L^2}
 &\le\frac{\eps}{\beta_0}\|a^\eps\|_{\widetilde L^\infty\dot B^{3/2}_{2,1}(\omega)}^{h;\beta_0/\eps}
 \le CM_\omega.
\end{aligned}
\]
Combining these estimates completes the proof of \eqref{eq:weightedconsequence}.

By the supports fixed in Appendix \ref{sec:analytic-tools}, $\De_j\Sl_{-N}\ne0$ implies $(3/4)2^j<2^{-N}$ and hence $j\le -N$. For $u$, the inequality $2^{3j/2}\le2^{-N}2^{j/2}$ on these blocks and \eqref{eq:unweighted} give the velocity bound in the first line of \eqref{eq:tails}. For $a$, every retained block satisfies $2^j\le2^{-N}<\beta_0/\eps$. On the blocks with $2^j\le|\Omega|\eps$ use \eqref{eq:lowexplicit}; on the others use \eqref{eq:lowinput}. Thus
\[
 \begin{aligned}
 \|\Sl_{-N}a\|_{\tn2\B{3/2}{2}}
 \le CM\sum_{2^j\le\min\{2^{-N},|\Omega|\eps\}}2^j
       +C2^{-N}\|a\|_{\tn2\B{1/2}{2}}^{m;|\Omega|\eps,\beta_0/\eps}
 \le CM2^{-N}.
 \end{aligned}
\]
For the high-frequency cutoff, $\De_j(I-\Sl_N)\ne0$ implies $j\ge N-1$. In particular, $2^j\ge1>|\Omega|\eps$ for all admissible $\eps$, since $|\Omega|\eps\le c_\delta\le1/2$. Moreover, $\om_j\ge2^{-\delta_0}\om_N$ by \eqref{eq:weight}. Applying \eqref{eq:weightedconsequence} and \eqref{eq:X}, we get 
\[
 \begin{aligned}
 \|(I-\dot S_N)(a^\varepsilon,u^\varepsilon)\|_{\widetilde L^2\dot B^{3/2}_{2,1}}
 \le\frac{C}{\omega_N}\|(a^\varepsilon,u^\varepsilon)\|_{\widetilde L^2\dot B^{3/2}_{2,1}(\omega)}
 \le \frac{CM_\omega}{\omega_N},\\
 \|(I-\dot S_N)u^\varepsilon\|_{L^1\dot B^{5/2}_{2,1}}
 \le \frac{C}{\omega_N}\sum_{j\ge N-1}\omega_j2^{5j/2}\|u_j^\varepsilon\|_{L^1L^2}
 \le \frac{CM_\omega}{\omega_N}.
\end{aligned}
\]
Combining the estimates completes the proof of \eqref{eq:tails}.

To obtain \eqref{eq:v-low-linear} from \eqref{eq:v-negative}, it suffices to insert the factor $2^j\lesssim2^{-K}$ in the retained dyadic blocks.

Interpolating the two norms in \eqref{eq:v-weight-new} by \eqref{eq:CLinterpolation}, we obtain
\[
 \|v\|_{\tn2\Bw{3/2}{2}}
 \le \|v\|_{\tn\infty\Bw{1/2}{2}}^{1/2}
       \|v\|_{L^1\Bw{5/2}{2}}^{1/2}\le V_\om/2.
\]
Since $\om_j\ge2^{-\delta_0}\om_N$ on $j\ge N-1$, this estimate and \eqref{eq:v-weight-new} bound the three high-frequency norms of $v$ in \eqref{eq:z-tail-new} by $CV_\om/\om_N$. For $\Pp u^\eps$, use \eqref{eq:weightedconsequence} for the $\tn\infty$ and $\tn2$ terms and \eqref{eq:tails} for the $L^1$ term. The $L^2$ boundedness of $\Pp$ on each block gives $CM_\om/\om_N$ for their sum. The triangle inequality proves \eqref{eq:z-tail-new}.

Split $a^\eps=\Sl_Na^\eps+(I-\Sl_N)a^\eps$. Comparing the dyadic weights and using \eqref{eq:unweighted}, we obtain
\[
 \eps\|\Sl_Na^\eps\|_{\tn\infty\B{3/2}{2}}
 \le C\eps2^N\|a^\eps\|_{\tn\infty\B{1/2}{2}}
 \le CM\eps2^N.
\]
The same tail bound, applied to the last norm of \eqref{eq:weightedconsequence}, gives
\[
 \eps\|(I-\Sl_N)a^\eps\|_{\tn\infty\B{3/2}{2}}
 \le\frac{C}{\om_N}\eps\|a^\eps\|_{\tn\infty\Bw{3/2}{2}}
 \le CM_\om/\om_N.
\]
Adding the two bounds proves \eqref{eq:density-closure}.

\end{proof}

\subsection{Proof of the low Mach number limit}
Fix $\Omega$ as in Theorem \ref{thm:main} and an integer $N$. With the tails controlled by Lemma \ref{lem:tails-full}, it remains to estimate $(a^\eps,\Qq u^\eps)$ on $\Sl_N-\Sl_{-N}$ and $\Pp u^\eps-v$ on $\Sl_N$.

We first estimate the acoustic variables on the band selected by $\Sl_N-\Sl_{-N}$ in $L^1_tL^3_x$ and $L^6_tL^3_x$.
The retained blocks satisfy $-N-N_0\le j\le N+N_0$. For this band estimate we require $|\Omega|\eps<2^{-N-N_0}$ and $2^{N+N_0}\le\beta_0/\eps$, so that every retained block lies in the middle range in \eqref{eq:hybrid}. By \eqref{eq:localization}, $\|a_j,u_j\|_3\le C2^{j/2}\|a_j,u_j\|_2$. By \eqref{eq:hybrid}, we obtain
\begin{equation}\label{eq:bandL1}
 \|(\Sl_N-\Sl_{-N})(a^\eps,u^\eps)\|_{L^1L^3}\le CM2^{2N},
 \qquad
 \|(\Sl_N-\Sl_{-N})(a^\eps,u^\eps)\|_{L^1L^2}\le CM2^{5N/2}.
\end{equation}
Applying $(I,\Qq)$ to \eqref{eq:cns} gives \eqref{eq:acoustic} with
\begin{equation}\label{eq:acoustic-sources}
f^\eps=-\diver(a^\eps u^\eps),\quad
g^\eps=\LL \Qq u^\eps-\Omega\Qq(e_3\times u^\eps)-\Qq \mathcal N_\eps[a^\eps,u^\eps].
\end{equation}
The nonlinear sources have already been estimated in Lemma \ref{prop:nonlinear-sources}. With unit weight, the three weighted factors on the right of \eqref{eq:nonlinear-master} are at most $CM$ by \eqref{eq:conversion} and $X^1_\eps\le M$; the other factors, including the indicated powers of $\eps$, are bounded by $CM$ by \eqref{eq:smallcoefficient} and $\eps\alpha_\delta\le\beta/2$. Using \eqref{eq:nonlinearquantity} and letting $T\to\infty$ gives
\[
 \|\diver(a^\eps u^\eps)\|_{L^1\B{1/2}{2}}
 +\|\mathcal N_\eps[a^\eps,u^\eps]\|_{L^1\B{1/2}{2}}\le CM^2.
\]
For the viscous and Coriolis terms, use the middle-frequency $L^1\B{5/2}{2}$ bound in \eqref{eq:hybrid}. Passing to $\B{1/3}{2}$ costs $2^{-j/6}$ for a nonlinear or second-order term and $2^{-13j/6}$ for the zeroth-order term. Since $j\ge-N-N_0$ on the band, \eqref{eq:localization} yields
\[
\begin{aligned}
 \|(\Sl_N-\Sl_{-N})\bigl(\diver(a^\eps u^\eps),\Qq \mathcal N_\eps[a^\eps,u^\eps]\bigr)\|_{L^1\B{1/3}{2}}
 &\le CM^22^{N/6},\\
 \|(\Sl_N-\Sl_{-N})\LL \Qq u^\eps\|_{L^1\B{1/3}{2}}
 &\le C\sum_{|j|\le N+N_0}2^{7j/3}\|\De_j\Qq u^\eps\|_{L^1L^2}
 \le CM2^{N/6},\\
 |\Omega|\|(\Sl_N-\Sl_{-N})\Qq(e_3\times u^\eps)\|_{L^1\B{1/3}{2}}
 &\le C|\Omega|\sum_{|j|\le N+N_0}2^{j/3}\|\De_ju^\eps\|_{L^1L^2}
 \le C|\Omega|M2^{13N/6}.
\end{aligned}
\]
Consequently,
\begin{equation}\label{eq:source}
 \|(\Sl_N-\Sl_{-N})(f^\eps,g^\eps)\|_{L^1\B{1/3}{2}}
 \le C(\Omega)M^22^{13N/6}.
\end{equation}
For the initial terms, \eqref{eq:data} and \eqref{eq:localization} provide
\[
 \|(\Sl_N-\Sl_{-N})(a_0,\Qq u_0)\|_{\B{1/3}{2}}
 \le C2^{N/6}\|(a_0,\Qq u_0)\|_{\B{1/2}{2}}
 \le CM2^{N/6}.
\]
Substituting this bound and \eqref{eq:source} into \eqref{eq:strichartz} gives
\begin{equation}\label{eq:bandL6-explicit}
 \|(\Sl_N-\Sl_{-N})(a^\eps,\Qq u^\eps)\|_{L^6L^3}
 \le C(1+|\Omega|)M^22^{13N/6}\eps^{1/6}.
\end{equation}
\begin{lemma}\label{prop:acoustic-cutoff}
For $N\ge1$ and $0<\eps\le\eps_N$ as in \eqref{eq:admissible-cutoffs}, the following estimates hold with a constant $C$ that may depend on $\Omega$ but is uniform in $N,\eps$ and the time interval:
\begin{equation}\label{eq:bandL2}
 \|(\Sl_N-\Sl_{-N})(a^\eps,\Qq u^\eps)\|_{L^2L^3}
 \le CM^{8/5}2^{21N/10}\eps^{1/10}
\end{equation}
and
\begin{equation}\label{eq:acmodulus}
 \|(a^\eps,\Qq u^\eps)\|_{\tn2\B1{3}}
 \le CM2^{-N}+CM_\om/\om_N+CM^{8/5}2^{31N/10}\eps^{1/10}.
\end{equation}
\end{lemma}
\begin{proof}
Applying interpolation to \eqref{eq:bandL1} and \eqref{eq:bandL6-explicit} respectively, with $\Qq$ bounded on $L^3$, gives
\[
 \|(\Sl_N-\Sl_{-N})(a^\eps,\Qq u^\eps)\|_{L^2L^3}
 \le (CM2^{2N})^{2/5}
       \bigl(CM^22^{13N/6}\eps^{1/6}\bigr)^{3/5}.
\]
The uniform $L^3$ bound for $\De_j$ and \eqref{eq:bandL2} give
\[
 \begin{aligned}
 \|(\Sl_N-\Sl_{-N})(a^\eps,\Qq u^\eps)\|_{\tn2\B1{3}}
 &=\sum_{j\le N+N_0}2^j\|\De_j(\Sl_N-\Sl_{-N})(a^\eps,\Qq u^\eps)\|_{L^2_tL^3_x}\\
 &\le C2^N\|(\Sl_N-\Sl_{-N})(a^\eps,\Qq u^\eps)\|_{L^2_tL^3_x}\\
 &\le CM^{8/5}2^{31N/10}\eps^{1/10}.
 \end{aligned}
\]
For the two tails, Bernstein's inequality \eqref{eq:localization} gives
$2^j\|\De_j h\|_{L^2_tL^3_x}\le C2^{3j/2}\|\De_j h\|_{L^2_tL^2_x}$.
Summing in $j$ and applying \eqref{eq:tails} to $\Sl_{-N}(a^\eps,\Qq u^\eps)$ and $(I-\Sl_N)(a^\eps,\Qq u^\eps)$ gives the first two terms of \eqref{eq:acmodulus}, since $\Qq$ is bounded on $L^2$.
\end{proof}

Set
\begin{equation}\label{eq:R}
 R^\eps=-\Pp((\Pp u^\eps)\cdot\nabla\Qq u^\eps+(\Qq u^\eps)\cdot\nabla\Pp u^\eps)
         -\Pp\{\frac{\eps a^\eps}{1+\eps a^\eps}\LL u^\eps\}.
\end{equation}
Since $\Qq u^\eps$ is a gradient field,
\[
\begin{aligned}
 (\Qq u^\eps)\cdot\nabla\Qq u^\eps&=\tfrac12\nabla|\Qq u^\eps|^2,\\
 \eps^{-1}\left(\frac{P'(1+\eps a^\eps)}{1+\eps a^\eps}-1\right)\nabla a^\eps
 &=\eps^{-2}\nabla \int_0^{\eps a^\eps}\left(\frac{P'(1+\tau)}{1+\tau}-1\right)\dd\tau,
\end{aligned}
\]
so both terms vanish under $\Pp$. To estimate the mixed convection terms in \eqref{eq:R}, write $p=\Pp u^\eps$ and $q=\Qq u^\eps$ in this calculation. Since $\partial_k q_i=\partial_i q_k$, we have, componentwise,
\[
 [(p\cdot\nabla)q+(q\cdot\nabla)p]_i
 =\partial_i(p\cdot q)+\sum_{k=1}^3 q_k(\partial_k p_i-\partial_i p_k).
\]
Consequently, with $(\nabla p)_{ik}=\partial_k p_i$,
\begin{equation}\label{eq:mixed-projection}
 \Pp\big((p\cdot\nabla)q+(q\cdot\nabla)p\big)
 =\Pp\big((\nabla p-(\nabla p)^{\mathsf T})q\big).
\end{equation}

\begin{lemma}\label{lem:R-quant-new}
For $0<\eps\le\eps_*(\Omega)$, the remainder in \eqref{eq:R} satisfies
\begin{equation}\label{eq:R-quant-new}
 \|R^\eps\|_{L^1\B{1/2}{2}}
 \le CM\bigl(\|\Qq u^\eps\|_{\tn2\B1{3}}
       +\eps\|a^\eps\|_{\tn\infty\B{3/2}{2}}+\eps M\bigr).
\end{equation}
In particular, $R^\eps\to0$ in $L^1(0,\infty;\B{1/2}{2})$ as $\eps\downarrow0$ for fixed $\Omega$.
\end{lemma}
\begin{proof}
The product estimate needed in \eqref{eq:mixed-projection} is
\[
 \|fh\|_{\B{1/2}{2}}\le C\|f\|_{\B1{3}}\|h\|_{\B{1/2}{2}}.
\]
Indeed, in Bony's decomposition \eqref{eq:bony}, the term $\dot T_fh$ is bounded by $C\|f\|_\infty\|h\|_{\B{1/2}{2}}$. The same bound holds for $\dot R(f,h)$ because $\sum_{j\le k+N_0}2^{j/2}\le C2^{k/2}$ and $\|f_\ell\|_\infty\le C\|f\|_\infty$. For the other paraproduct, H\"older's inequality with $(3,6)$ and Bernstein's inequality give
\[
 \|\dot T_h f\|_{\B{1/2}{2}}
 \le C\|h\|_3\sum_k 2^{k/2}\|f_k\|_6
 \le C\|h\|_{\B{1/2}{2}}\sum_k2^k\|f_k\|_3.
\]
The embeddings $\B1{3}\hookrightarrow L^\infty$ and $\B{1/2}{2}\hookrightarrow L^3$ prove the estimate. Apply it to the right-hand side of \eqref{eq:mixed-projection} with $f$ a component of $q$ and $h$ a first derivative of a component of $p$. By \eqref{eq:CLorder}, H\"older's inequality in time and \eqref{eq:unweighted}, the convection contribution is at most
\[
 C\|\Qq u^\eps\|_{\tn2\B1{3}}\|\Pp u^\eps\|_{\tn2\B{3/2}{2}}
 \le CM\|\Qq u^\eps\|_{\tn2\B1{3}} .
\]
The component identity, initially for smooth fields, passes to the solution by dyadic truncation, using this product estimate and \eqref{eq:critical-time-full}.

For the viscosity contribution, split $u^\eps$ at the fixed cutoff $\Sl_1$. If $\De_j(I-\Sl_1)\ne0$, then $j\ge0$ and $2^j\ge1>|\Omega|\eps$. Hence \eqref{eq:hybrid} gives
$\|(I-\Sl_1)u^\eps\|_{L^1\B{5/2}{2}}\le CM$.
On the support of $\Sl_1$, Bernstein's inequality gives
$\|\Sl_1u^\eps\|_{\tn2\B{5/2}{2}}\le C\|u^\eps\|_{\tn2\B{3/2}{2}}$.
Apply the composition estimate \eqref{eq:compositionnew} to $z/(1+z)$, and use \eqref{eq:critical-product} with time exponents $(2,2)$ and $(\infty,1)$, respectively. This yields
\[
\begin{aligned}
 \left\|\frac{\eps a^\eps}{1+\eps a^\eps}\LL u^\eps\right\|_{L^1\B{1/2}{2}}
 &\le C\eps\|a^\eps\|_{\tn2\B{3/2}{2}}\|\Sl_1u^\eps\|_{\tn2\B{5/2}{2}}+C\eps\|a^\eps\|_{\tn\infty\B{3/2}{2}}
              \|(I-\Sl_1)u^\eps\|_{L^1\B{5/2}{2}}\\
 &\le C\eps M^2+CM\eps\|a^\eps\|_{\tn\infty\B{3/2}{2}} .
\end{aligned}
\]
Together with the convection estimate and the boundedness of $\Pp$, this proves \eqref{eq:R-quant-new}. For each fixed $N$, take $\eps\downarrow0$ in \eqref{eq:acmodulus} and \eqref{eq:density-closure}. It follows from \eqref{eq:R-quant-new} that
\[
 \limsup_{\eps\downarrow0}\|R^\eps\|_{L^1\B{1/2}{2}}
 \le CM\bigl(M2^{-N}+M_\om/\om_N\bigr).
\]
Letting $N\to\infty$ proves $R^\eps\to0$ in $L^1\B{1/2}{2}$.
\end{proof}

Using the identity
\[
 (\Pp u^\eps)\cdot\nabla\Pp u^\eps-v\cdot\nabla v
 =(\Pp u^\eps-v)\cdot\nabla\Pp u^\eps+v\cdot\nabla(\Pp u^\eps-v),
\]
and subtracting \eqref{eq:ins} from the projected form of \eqref{eq:cns}, we obtain
\begin{equation}\label{eq:z}
\left\{\begin{aligned}
&\partial_t(\Pp u^\eps-v)-\mu\Delta(\Pp u^\eps-v)
       +\Omega\Pp\bigl(e_3\times(\Pp u^\eps-v)\bigr)\\
&\quad=-\Pp\bigl((\Pp u^\eps-v)\cdot\nabla\Pp u^\eps
                         +v\cdot\nabla(\Pp u^\eps-v)\bigr)
       +R^\eps-\Omega\Pp(e_3\times\Qq u^\eps),\\
&(\Pp u^\eps-v)(0)=0.
\end{aligned}\right.
\end{equation}

To treat the last source in \eqref{eq:z}, which the acoustic bound does not control in $L^1(0,\infty)$, we use the continuity equation. With $\widehat{\Delta f}(\xi)=-|\xi|^2\widehat f(\xi)$,
\[
 \widehat{\Qq}(\xi)=\frac{\xi\otimes\xi}{|\xi|^2},\qquad
 \widehat{\Pp}(\xi)=I-\frac{\xi\otimes\xi}{|\xi|^2},\qquad
 \nabla\Delta^{-1}\diver=\Qq.
\]
Applying $\nabla\Delta^{-1}$ to $\diver u=-\eps\partial_ta-\eps\diver(au)$ gives
\begin{equation}\label{eq:qtime}
 (\Qq u^\eps)=-\eps\nabla\Delta^{-1}\partial_ta^\eps-\eps\Qq(a^\eps u^\eps).
\end{equation}
Set $b=\eps\Omega\Pp(e_3\times\nabla\Delta^{-1}a^\eps)$. Applying $-\Omega\Pp(e_3\times\cdot)$ to \eqref{eq:qtime} and commuting the spatial multipliers with $\partial_t$, we find
\begin{equation}\label{eq:rotidentity}
 -\Omega\Pp(e_3\times (\Qq u^\eps))=\partial_tb+\eps\Omega\Pp(e_3\times\Qq(a^\eps u^\eps)).
\end{equation}
The equation for $\Pp u^\eps-v-b$ contains $\mu\Delta b-\Omega\Pp(e_3\times b)$ in place of $\partial_tb$. To obtain time integrability, impose a lower frequency cutoff: for  $K\ge1$ and $N\ge1$, set
\begin{equation}\label{eq:y-def-new}
 \begin{aligned}
 y_{K,N}^\eps&=\Sl_N(I-\Sl_{-K})(\Pp u^\eps-v-b),\\
 r_{K,N}^\eps&=(I-\Sl_N)(\Pp u^\eps-v)+\Sl_N\Sl_{-K} (\Pp u^\eps-v)+\Sl_N(I-\Sl_{-K}) b.
 \end{aligned}
\end{equation}
Then $\Pp u^\eps-v=y_{K,N}^\eps+r_{K,N}^\eps$, and $y=y_{K,N}^\eps$ satisfies
\begin{equation}\label{eq:y}
\left\{\begin{aligned}
&\partial_t y-\mu\Delta y+\Omega\Pp(e_3\times y)=-\Sl_N(I-\Sl_{-K})\Pp
       \bigl((\Pp u^\eps-v)\cdot\nabla\Pp u^\eps+v\cdot\nabla(\Pp u^\eps-v)\bigr)\\
&\qquad+\Sl_N(I-\Sl_{-K})R^\eps+G_{K,N}^\eps,\\
&y(0)=-\Sl_N(I-\Sl_{-K}) b(0),
\end{aligned}\right.
\end{equation}
where
\begin{equation}\label{eq:correction-source-definition}
\begin{aligned}
G_{K,N}^\eps
 &=\eps\Omega\Sl_N(I-\Sl_{-K})\Pp(e_3\times\Qq(^\eps u^\eps))\\
 &\quad+\mu\Delta\Sl_N(I-\Sl_{-K})b
       -\Omega\Pp\bigl(e_3\times\Sl_N(I-\Sl_{-K})b\bigr).
\end{aligned}
\end{equation}
The cutoffs commute with the linear operators. We substitute $\Pp u-v=y+r$ inside the nonlinear terms without commuting the cutoffs through multiplication.

\begin{lemma}\label{lem:rG-new}
There exists $C=C(\mu,\Omega,\beta_0,M,v)$, independent of $N,K,\eps$, such that for all integers $N,K\ge1$ and all $0<\eps\le\eps_*$ with $|\Omega|\eps\le2^{-K-3}$, we have
\begin{align}
 &\|r_{K,N}^\eps\|_{\tn\infty\B{1/2}{2}\cap\tn2\B{3/2}{2}}
 \le C\left(
 \frac{M_\om+V_\om}{\om_N}+2^{-K}+\eps\right),
 \label{eq:r}\\
 &\|G_{K,N}^\eps\|_{L^1\B{1/2}{2}}
 \le C\eps(1+2^{3K}),\qquad
 \|y(0)\|_{\B{1/2}{2}}\le C\eps.
 \label{eq:G}
\end{align}
\end{lemma}
\begin{proof}
By the cutoff supports fixed in Appendix \ref{sec:analytic-tools}, the condition $\De_j(I-\Sl_{-K})\ne0$ implies \(2^{j+1}>\frac34\,2^{-K}, 2^j>\frac38\,2^{-K}>|\Omega|\eps,\) so all blocks retained by $(I-\Sl_{-K})$ satisfy $2^j>|\Omega|\eps$.

By \eqref{eq:localization}, \eqref{eq:unweighted},
\eqref{eq:v-negative} and \eqref{eq:z-tail-new},
we obtain
\[
 \begin{aligned}
 \|(I-\Sl_N)(\Pp u^\eps-v)\|_{\tn\infty\B{1/2}{2}\cap\tn2\B{3/2}{2}}
 &\le C\frac{M_\om+V_\om}{\om_N},\\
 \|\Sl_N\Sl_{-K}(\Pp u^\eps-v)\|_{
 \tn\infty\B{1/2}{2}\cap\tn2\B{3/2}{2}}
 &\le C2^{-K}\|\Pp u^\eps-v\|_{\tn\infty\B{-1/2}{2}\cap\tn2\B{1/2}{2}}\\
 &\le C2^{-K}\left(\|u^\eps\|_{\tn\infty\B{-1/2}{2}\cap\tn2\B{1/2}{2}}+\|v\|_{\tn\infty\B{-1/2}{2}\cap\tn2\B{1/2}{2}}\right)\\
 &\le C2^{-K}(M+V).
 \end{aligned}
\]

By \eqref{eq:localization} and \eqref{eq:unweighted},
we obtain
\[
\begin{aligned}
\|b\|_{\tn\infty\B{1/2}{2}}
&\le C|\Omega|\eps\|a^\eps\|_{\tn\infty\B{-1/2}{2}}
\le C|\Omega|\eps M,
\\
\|\Sl_N(I-\Sl_{-K})b\|_{\tn2\B{3/2}{2}}
&\le C|\Omega|\eps
\sum_{j\ge-K-1}2^{j/2}\|\De_j a^\eps\|_{L^2L^2}
\\
&\le C|\Omega|\eps\left(
 \|a^\eps\|_{\tn2\B{1/2}{2}}^{m;|\Omega|\eps,\beta_0/\eps}
 +\frac{\eps}{\beta_0}\|a^\eps\|_{\tn2\B{3/2}{2}}^{h;\beta_0/\eps}\right)
 \le C|\Omega|\eps M .
\end{aligned}
\]
Indeed, $2^j\ge2^{-K-1}>|\Omega|\eps$ throughout the sum. The middle frequencies are covered by \eqref{eq:lowinput}; above $\beta_0/\eps$, $2^{-j}<\eps/\beta_0$ and \eqref{eq:unweighted} applies.
Combining the above estimates with \eqref{eq:y-def-new}
yields \eqref{eq:r}.

At $t=0$, by \eqref{eq:y}, \eqref{eq:localization}
and \eqref{eq:data}, we obtain
\[
\begin{aligned}
\|y(0)\|_{\B{1/2}{2}}
=\|\Sl_N(I-\Sl_{-K})b(0)\|_{\B{1/2}{2}}
&\le C|\Omega|\eps\|a_0\|_{\B{-1/2}{2}}
\\
&\le C|\Omega|\eps
\|a_0\|_{\dot B^{-3/2}_{2,\infty}\cap\B{3/2}{2}}
\\
&\le C|\Omega|\eps M.
\end{aligned}
\]
By \eqref{eq:critical-product}, H\"older's inequality
and \eqref{eq:unweighted}, we have
\[
\begin{aligned}
\|a^\eps u^\eps\|_{L^1\B{1/2}{2}}
&\le C\|a^\eps\|_{L^2\B{3/2}{2}}
\|u^\eps\|_{L^2\B{1/2}{2}}
\\
&\le C\|a^\eps\|_{\tn2\B{3/2}{2}}
\|u^\eps\|_{\tn2\B{1/2}{2}}
\le CM^2.
\end{aligned}
\]
For the diffusion and rotation terms in $G_{K,N}^\eps$, since $2^j\ge 2^{-K-1}>|\Omega|\eps$ whenever
$\De_j(I-\Sl_{-K})\ne0$, by \eqref{eq:hybrid},
we obtain
\[
 \begin{aligned}
 \|(I-\Sl_{-K})a^\eps\|_{L^1\B{3/2}{2}}
 &\le C\sum_{j\ge-K-1}2^{3j/2}\|a_j^\eps\|_{L^1L^2}\\
 &\le C2^K\|a^\eps\|_{L^1\B{5/2}{2}}^{m;|\Omega|\eps,\beta_0/\eps}+C\|a^\eps\|_{L^1\B{3/2}{2}}^{h;\beta_0/\eps}\\
 &\le CM(2^K+\eps),\\
 \|(I-\Sl_{-K})a^\eps\|_{L^1\B{-1/2}{2}}
 &\le C\sum_{j\ge-K-1}2^{-j/2}\|a_j^\eps\|_{L^1L^2}\\
 &\le C2^{3K}\|a^\eps\|_{L^1\B{5/2}{2}}^{m;|\Omega|\eps,\beta_0/\eps}+C\frac{\eps^2}{\beta_0^2}\|a^\eps\|_{L^1\B{3/2}{2}}^{h;\beta_0/\eps}\\
 &\le CM(2^{3K}+\eps^3).
 \end{aligned}
\] Applying \eqref{eq:localization} to $\Delta b$ and $\Omega\Pp(e_3\times b)$ concludes that
\[
 \begin{aligned}
 \|\Delta (I-\Sl_{-K}) b\|_{L^1\B{1/2}{2}}
 &\le C|\Omega|M(\eps2^K+\eps^2),\\
 \|\Omega\Pp(e_3\times (I-\Sl_{-K}) b)\|_{L^1\B{1/2}{2}}
 &\le C\Omega^2M(\eps2^{3K}+\eps^4).
 \end{aligned}
\]
Substitute the bound for $au$ and the last two bounds into \eqref{eq:correction-source-definition}. The uniform boundedness of $\Sl_N$ gives
\[
\begin{aligned}
 \|G_{K,N}^\eps\|_{L^1\B{1/2}{2}}
 &\le C\Bigl[\eps|\Omega|M^2
       +\mu|\Omega|M(\eps2^K+\eps^2)
+|\Omega|^2M(\eps2^{3K}+\eps^4)\Bigr]\\
 &\le C\eps\Bigl[|\Omega|M^2
          +(\mu|\Omega|+|\Omega|^2)M\Bigr](1+2^{3K}),
\end{aligned}
\]
since $0<\eps\le1$, $K\ge1$, this proves \eqref{eq:G}.
\end{proof}

\begin{lemma}\label{prop:lowdiff-new}
Assume the preceding uniform bounds. Let $N\ge1$ and $K\ge1$ be integers. Suppose that $0<\eps\le\eps_*$ satisfies $|\Omega|\eps\le2^{-K-3}$, as in Lemma \ref{lem:rG-new}. Then there is a constant $C_*=C_*(\mu,\Omega,M,v)$, independent of $N,K,\eps$, such that
\begin{equation}\label{eq:lowdiff-new}
 \|\Sl_N(\Pp u^\eps-v)\|_{\tn\infty\B{1/2}{2}\cap\tn2\B{3/2}{2}}
 \le C_*\left(
 \|R^\eps\|_{L^1\B{1/2}{2}}
 +\frac{M_\om+V_\om}{\om_N}+2^{-K}
 +\eps(1+2^{3K})\right).
\end{equation}
\end{lemma}
\begin{proof}
Fix $N,K,T$ and write $y=y^\eps_{K,N}, r=r^\eps_{K,N}$. Let $F$ denote the right-hand side of \eqref{eq:y}. Arguing as in the proof of Lemma \ref{lem:stokes}, we obtain
\[
\frac{\mathrm d}{\mathrm dt}\|y_j\|_2
+c\mu2^{2j}\|y_j\|_2
\le\|\dot\Delta_j F\|_2.
\]
At fixed $N,K$, the multiplier defining $y$ is supported in $(3/4)2^{-K}\le|\xi|\le2^N$ by \eqref{eq:y-def-new}. Only finitely many $y_j$ contribute. Multiplying by $2^{j/2}$ and summing over these blocks gives
\[
\frac{\mathrm d}{\mathrm dt}
\|y\|_{\dot B^{1/2}_{2,1}}
+c\mu\|y\|_{\dot B^{5/2}_{2,1}}
\le\|F\|_{\dot B^{1/2}_{2,1}}.
\]
Substituting $\Pp u^\eps-v=y+r$ into \eqref{eq:y},
by \eqref{eq:localization} and \eqref{eq:critical-product},
we have
\[
\begin{aligned}
&\left\|\Sl_N(I-\Sl_{-K})\Pp
\big((y+r)\cdot\nabla\Pp u^\eps
+v\cdot\nabla(y+r)\big)
\right\|_{\B{1/2}{2}}
\\
&\quad\le C\left(
\|y+r\|_{\B{3/2}{2}}
\|\nabla\Pp u^\eps\|_{\B{1/2}{2}}
+\|v\|_{\B{3/2}{2}}
\|\nabla(y+r)\|_{\B{1/2}{2}}
\right)
\\
&\quad\le C
\bigl(\|\Pp u^\eps\|_{\B{3/2}{2}}
+\|v\|_{\B{3/2}{2}}\bigr)
\bigl(\|y\|_{\B{3/2}{2}}
+\|r\|_{\B{3/2}{2}}\bigr).
\end{aligned}
\]
For the part of the source involving $y$, interpolation \eqref{eq:CLinterpolation} and Young's inequality give
\[
\begin{aligned}
 C\bigl(\|\Pp u^\eps\|_{\B{3/2}{2}}+\|v\|_{\B{3/2}{2}}\bigr)\|y\|_{\B{3/2}{2}}
 &\quad\le C\bigl(\|\Pp u^\eps\|_{\B{3/2}{2}}+\|v\|_{\B{3/2}{2}}\bigr)
       \|y\|_{\B{1/2}{2}}^{1/2}\|y\|_{\B{5/2}{2}}^{1/2}\\
 &\quad\le\frac{c\mu}{2}\|y\|_{\B{5/2}{2}}
   +C\bigl(\|\Pp u^\eps\|_{\B{3/2}{2}}+\|v\|_{\B{3/2}{2}}\bigr)^2\|y\|_{\B{1/2}{2}}.
\end{aligned}
\]
Absorbing the first term into the dyadic dissipation after summation gives
\begin{equation}\label{eq:lowdiff-ode}
\begin{aligned}
&\frac{\dd}{\dd t}\|y\|_{\B{1/2}{2}}+\frac{c\mu}{2}\|y\|_{\B{5/2}{2}}\\
&\quad\le C\bigl(\|\Pp u^\eps\|_{\B{3/2}{2}}+\|v\|_{\B{3/2}{2}}\bigr)^2
                      \|y\|_{\B{1/2}{2}}\\
&\qquad+C\bigl(\|\Pp u^\eps\|_{\B{3/2}{2}}+\|v\|_{\B{3/2}{2}}\bigr)
                  \|r\|_{\B{3/2}{2}}
 +C\|R^\eps\|_{\B{1/2}{2}}+\|G_{K,N}^\eps\|_{\B{1/2}{2}}.
\end{aligned}
\end{equation}
By \eqref{eq:unweighted}, \eqref{eq:v-global-quant}, \eqref{eq:CLinterpolation} and \eqref{eq:CLorder}, the coefficient in \eqref{eq:lowdiff-ode} satisfies
\begin{equation}\label{eq:lowdiff-Lambda}
\int_0^\infty
 \bigl(\|(\Pp u^\eps)(t)\|_{\B{3/2}{2}}+\|v(t)\|_{\B{3/2}{2}}\bigr)^2\dd t
\le 2\bigl(CM^2+\|v\|_{\tn2\B{3/2}{2}}^2\bigr).
\end{equation}
Apply Gronwall to \eqref{eq:lowdiff-ode}, using \eqref{eq:lowdiff-Lambda}. Cauchy--Schwarz controls the $r$ term by the square root of \eqref{eq:lowdiff-Lambda} times $\|r\|_{L^2_T\B{3/2}{2}}\le\|r\|_{\tn2_T\B{3/2}{2}}$. This gives
\begin{equation}\label{eq:lowdiff-ordinary}
\begin{aligned}
\|y\|_{L^\infty_T\B{1/2}{2}}+\|y\|_{L^1_T\B{5/2}{2}}\le C\bigl(\|y(0)\|_{\B{1/2}{2}}+\|R^\eps\|_{L^1_T\B{1/2}{2}}
 +\|G_{K,N}^\eps\|_{L^1_T\B{1/2}{2}}
 +\|r\|_{\tn2_T\B{3/2}{2}}\bigr).
\end{aligned}
\end{equation}
For the Chemin--Lerner norm, apply \eqref{eq:stokes-proved} to \eqref{eq:y}. The $y$ part of the source is bounded by Cauchy--Schwarz, \eqref{eq:lowdiff-Lambda}, and pointwise interpolation from \eqref{eq:CLinterpolation}:
\[
\begin{aligned}
\int_0^T\bigl(\|\Pp u^\eps\|_{\B{3/2}{2}}+\|v\|_{\B{3/2}{2}}\bigr)
                    \|y\|_{\B{3/2}{2}}\dd t
\le C\|y\|_{L^\infty_T\B{1/2}{2}}^{1/2}
                       \|y\|_{L^1_T\B{5/2}{2}}^{1/2}.
\end{aligned}
\]
Using \eqref{eq:lowdiff-ordinary}, then treating $r,R^\eps,G_{K,N}^\eps$ as above, we obtain from \eqref{eq:stokes-proved}
\begin{equation}\label{eq:lowdiff-explicit}
\begin{aligned}
 \|y\|_{\tn\infty_T\B{1/2}{2}}+\|y\|_{L^1_T\B{5/2}{2}}
 \le C\bigl(\|y(0)\|_{\B{1/2}{2}}+\|R^\eps\|_{L^1_T\B{1/2}{2}}
 +\|G_{K,N}^\eps\|_{L^1_T\B{1/2}{2}}+\|r\|_{\tn2_T\B{3/2}{2}}\bigr),
\end{aligned}
\end{equation}
uniformly in $N,K,\eps,T$. Let $T\to\infty$ by monotone convergence, and use \eqref{eq:CLinterpolation} to obtain the $\tn2\B{3/2}{2}$ bound for $y$. From its definition \eqref{eq:y-def-new},
\[
 \Sl_N(\Pp u^\eps-v)=y+\Sl_N\Sl_{-K} (\Pp u^\eps-v)+\Sl_N(I-\Sl_{-K}) b.
\]
The low-frequency and $b$ estimates in the proof of Lemma \ref{lem:rG-new} bound the last two terms by $C(2^{-K}+\eps)$. Insert \eqref{eq:r} and \eqref{eq:G} into \eqref{eq:lowdiff-explicit}. This proves \eqref{eq:lowdiff-new}.
\end{proof}

\begin{proof}[\textbf{Proof of Theorem \ref{thm:main}}]
Fix the weight $\om$ from \eqref{eq:weighteddata}, the cutoff $\beta_0$ of Lemma \ref{lem:high-full}, and $M$ from \eqref{eq:external-input}. Choose $\delta,\alpha_\delta,\Omega_\delta$ as in Proposition \ref{hyp:weighted}, and take
\[
 \Omega_*\ge\max\{\Omega_0,\,\Omega_\delta,\,1+\mu\Theta(\mu^{-1}\Pp u_0)\}.
\]
Then \eqref{eq:IT-threshold} holds strictly for $|\Omega|\ge\Omega_*$.

For fixed $|\Omega|\ge\Omega_*$, choose $0<\eps_*(\Omega)\le\min\{1,c_0/|\Omega|\}$ to meet all restrictions of Proposition \ref{hyp:weighted}, including initial positivity. Estimate \eqref{eq:positivity-prior} gives $1-r_0\le\rho^\eps\le1+r_0$ for all time. Propositions \ref{hyp:weighted} and \ref{prop:incomp} give the weighted bounds, independently of $N$.

Increasing $M_\om$ if necessary, we assume $M_\om\ge1+M$. For each integer $N\ge1$, set
\begin{equation}\label{eq:admissible-cutoffs}
 \eps_N=\min\left\{1,\eps_*,\,
 c_*2^{-N}\min\{\beta_0,(1+|\Omega|)^{-1}\}\right\}.
\end{equation}
Take $c_*=2^{-N_0-3}$. For $0<\eps\le\eps_N$, we then have $|\Omega|\eps<2^{-N-N_0}$ and $\eps2^{N+N_0}\le\beta_0/8$. Thus the enlarged band lies in the middle range, and the condition $|\Omega|\eps\le 2^{-N-3}$ in Lemma \ref{lem:rG-new} holds with $K=N$. For each fixed $N$, $\eps_N>0$, so we may let $\eps\downarrow0$ before taking $N\to\infty$. All time norms below are over $(0,\infty)$; constants are independent of $N,\eps$.

\medskip
\noindent\textbf{To prove \eqref{eq:limitac}: vanishing of the acoustic variables.}
For fixed $N$, \eqref{eq:acmodulus} holds for every $0<\eps\le\eps_N$. Letting $\eps\downarrow0$ gives
\[
 \limsup_{\eps\downarrow0}\|(a^\eps,\Qq u^\eps)\|_{\tn2\B1{3}}
 \le CM2^{-N}+CM_\om/\om_N .
\]
Both terms tend to zero as $N\to\infty$, proving \eqref{eq:limitac}.

\medskip
\noindent\textbf{To prove \eqref{eq:limitp}: convergence of the incompressible part of the velocity.}
Fix $N\ge1$ and take $K=N$ in \eqref{eq:lowdiff-new}, which applies for $0<\eps\le\eps_N$ by \eqref{eq:admissible-cutoffs}. By Lemma \ref{lem:R-quant-new}, $R^\eps\to0$ in $L^1(0,\infty;\B{1/2}{2})$. Since $\eps(1+2^{3N})\to0$ at fixed $N$, \eqref{eq:lowdiff-new} gives
\begin{equation}\label{eq:projected-low-limsup}
 \limsup_{\eps\downarrow0}
 \|\Sl_N(\Pp u^\eps-v)\|_{\tn\infty\B{1/2}{2}\cap\tn2\B{3/2}{2}}
 \le C_*\left(2^{-N}+\frac{M_\om+V_\om}{\om_N}\right).
\end{equation}
The complementary frequencies contribute at most $C(M_\om+V_\om)/\om_N$ by \eqref{eq:z-tail-new}. Adding this bound to \eqref{eq:projected-low-limsup} and letting $N\to\infty$ proves \eqref{eq:limitp}, since $C_*,M_\om,V_\om$ are independent of $N$ and $\om_N\to\infty$.

\medskip
\noindent\textbf{To prove \eqref{eq:limitrho}: convergence of the density to the constant state.}
Since $\rho^\eps-1=\eps a^\eps$, \eqref{eq:density-closure} gives, for each fixed $N$,
\[
 \limsup_{\eps\downarrow0}\|\rho^\eps-1\|_{\tn\infty\B{3/2}{2}}
 \le \limsup_{\eps\downarrow0}\bigl(CM\eps2^N+CM_\om/\om_N\bigr)
 =CM_\om/\om_N.
\]
Letting $N\to\infty$ proves \eqref{eq:limitrho}.

Since $u^\eps-v=(\Pp u^\eps-v)+\Qq u^\eps$, Bernstein's inequality \eqref{eq:localization}, applied to each dyadic block as in Lemma \ref{prop:acoustic-cutoff}, gives
\[
 \|u^\eps-v\|_{\tn2(0,\infty;\B1{3})}
 \le C\|\Pp u^\eps-v\|_{\tn2(0,\infty;\B{3/2}{2})}
      +\|\Qq u^\eps\|_{\tn2(0,\infty;\B1{3})}
 \longrightarrow0
\]
by \eqref{eq:limitac} and \eqref{eq:limitp}. By \eqref{eq:CLorder}, the convergence also holds in $L^2(0,\infty;\B1{3})$.

\end{proof}

\begin{corollary}\label{cor:finite-dissipation}
Under the hypotheses of Theorem \ref{thm:main}, for every $0<T<\infty$,
\[
 \Pp u^\eps-v\longrightarrow0
 \qquad\text{in } L^1(0,T;\B{5/2}{2})\quad\text{as }\eps\downarrow0.
\]
\end{corollary}
\begin{proof}
On the support of $\Sl_N$, only blocks with $2^j\le C2^N$ contribute. Comparing their Besov weights and applying Cauchy--Schwarz on $(0,T)$ gives
\[
 \|\Sl_N(\Pp u^\eps-v)\|_{L^1(0,T;\B{5/2}{2})}
 \le C2^N T^{1/2}
 \|\Pp u^\eps-v\|_{\tn2(0,T;\B{3/2}{2})}.
\]
For fixed $T,N$ the right-hand side tends to zero by \eqref{eq:limitp}. Restricting the $L^1\B{5/2}{2}$ estimate in \eqref{eq:z-tail-new} to $(0,T)$ then yields
\[
 \limsup_{\eps\downarrow0}\|\Pp u^\eps-v\|_{L^1(0,T;\B{5/2}{2})}
 \le \frac{C(M_\om+V_\om)}{\om_N}.
\]
Let $N\to\infty$. The factor $T^{1/2}$ in the low-frequency estimate restricts this argument to finite intervals.
\end{proof}

\appendix
\section{Function spaces and nonlinear estimates}\label{sec:analytic-tools}\label{sec:nonlinear}\label{sec:prelim}
All spatial spaces are over $\R^3$, and $\|f\|_p=\|f\|_{L^p(\R^3)}$, using the Euclidean length for vector-valued $f$. We use the homogeneous Littlewood--Paley decomposition of \cite[Chapter 2]{BCD} and \cite[p.~1367]{DH}. Choose a real radial function $\chi\in C_c^\infty(\R^3)$, nonincreasing in $|\xi|$, equal to one on $|\xi|\le3/4$ and zero on $|\xi|\ge1$, and set
\[
 \varphi(\xi)=\chi(\xi/2)-\chi(\xi),\qquad
 \De_j=\varphi(2^{-j}D),\qquad \Sl_j=\chi(2^{-j}D).
\]
Here $m(D)$ is the Fourier multiplier with symbol $m$. Following \cite{DH}, we work in $\mathcal S'_h(\R^3)$, the space of tempered distributions $f$ such that $\lim_{j\to-\infty}\|\Sl_jf\|_\infty=0$. By telescoping and the low-frequency condition,
\[
 f=\sum_{j\in\mathbb Z}f_j\quad\text{in }\mathcal S',\qquad
 f_j=\De_jf,\qquad \Sl_kf=\sum_{j<k}f_j.
\]
These blocks satisfy $\operatorname{supp}\widehat f_j\subset\{(3/4)2^j\le|\xi|\le2^{j+1}\}$. Since $0\le\varphi\le1$ and $[3/4,2]\subset[1/2,2]$, this dyadic partition is admissible in \cite[Section~2]{FW}. We use it also in \eqref{eq:external-input}, so that the truncated sums there refer to the same blocks. For $s\in\R$ and $1\le p,\sigma\le\infty$, the homogeneous Besov space consists of the above representatives with finite norm
\[
 \|f\|_{\dot B^s_{p,\sigma}}
 =\big\|\bigl(2^{js}\|\De_jf\|_p\bigr)_{j\in\mathbb Z}\big\|_{\ell^\sigma(\mathbb Z)}.
\]
We use the homogeneous and inhomogeneous Sobolev norms of \cite[Chapter~1]{BCD}: for $1<p<\infty$,
\[
 \|f\|_{\dot H^s_p}=\|(-\Delta)^{s/2}f\|_p,\qquad
 \dot H^s=\dot H^s_2,\qquad
 \|f\|_{H^s}=\|(1-\Delta)^{s/2}f\|_2.
\]

Let $I\subset[0,\infty)$ be an interval. For a Banach space $X$, the usual time norm is
\[
 \|f\|_{L^r(I;X)}=
 \begin{cases}
 \displaystyle\left(\int_I\|f(t)\|_X^r\,\dd t\right)^{1/r},&1\le r<\infty,\\[3pt]
 \displaystyle\mathop{\rm ess\,sup}_{t\in I}\|f(t)\|_X,&r=\infty.
 \end{cases}
\]
In particular, $L^r_tL^p_x$ means $L^r(I;L^p(\R^3))$. As in \cite[p.~1367]{DH} and \cite[Section~2, p.~4]{FW}, we distinguish
\[
\begin{aligned}
 \|f\|_{L^r(I;\dot B^s_{p,\sigma})}
 &=\Big\|\big\|\bigl(2^{js}\|\De_jf(t)\|_p\bigr)_j\big\|_{\ell^\sigma}\Big\|_{L^r(I)},\\
 \|f\|_{\tn r(I;\dot B^s_{p,\sigma})}
 &=\big\|\bigl(2^{js}\|\De_jf\|_{L^r(I;L^p)}\bigr)_j\big\|_{\ell^\sigma}.
\end{aligned}
\]
The second is the Chemin--Lerner norm. The subscript $T$ denotes $(0,T)$; omitted intervals are understood from the context, with global norms taken over $(0,\infty)$.

The notation for time continuity is that of \cite[Section~2, p.~4]{FW}:
\[
 \widetilde C(I;\dot B^s_{p,\sigma})
 =C(I;\dot B^s_{p,\sigma})\cap\tn\infty(I;\dot B^s_{p,\sigma}).
\]
For an intersection of spatial spaces, this condition is imposed in each space.

Fix $0<\delta_0<1/8$. We use an acceptable frequency weight in the sense of \cite[Definition~2.1]{GYZ}, chosen so that the adjacent-weight bound also holds at $j=0$:
\begin{equation}\label{eq:weight}
\om_j=1\quad(j\le0),\qquad
1\le\om_j\le\om_{j+1}\le2^{\delta_0}\om_j\quad(j\in\mathbb Z).
\end{equation}
Lemma \ref{lem:choose-weight} provides a weight adapted to the initial data, with $\om_j\to\infty$. The weighted norms of \cite[Section 2]{GYZ} are
\[
\begin{aligned}
 \|f\|_{\dot B^s_{p,\sigma}(\om)}
 &=\big\|\bigl(\om_j2^{js}\|\De_jf\|_p\bigr)_j\big\|_{\ell^\sigma},\\
 \|f\|_{L^r(I;\dot B^s_{p,\sigma}(\om))}
 &=\big\|\|f(t)\|_{\dot B^s_{p,\sigma}(\om)}\big\|_{L^r(I)},\\
 \|f\|_{\tn r(I;\dot B^s_{p,\sigma}(\om))}
 &=\big\|\bigl(\om_j2^{js}\|\De_jf\|_{L^r(I;L^p)}\bigr)_j\big\|_{\ell^\sigma}.
\end{aligned}
\]
The choice $\om_j=1$ gives the unweighted norms. For $L\ge1$, the truncated weight $\om_j^{(L)}=\min\{\om_j,L\}$ also satisfies \eqref{eq:weight}. All weighted estimates below hold for $\om^{(L)}$ with constants independent of $L$.

Minkowski's inequality gives
\begin{equation}\label{eq:CLorder}
\begin{aligned}
 \|f\|_{L^r(I;\dot B^s_{p,\sigma}(\om))}
 &\le\|f\|_{\tn r(I;\dot B^s_{p,\sigma}(\om))}
 &&\text{if }\sigma\le r,\\
 \|f\|_{\tn r(I;\dot B^s_{p,\sigma}(\om))}
 &\le\|f\|_{L^r(I;\dot B^s_{p,\sigma}(\om))}
 &&\text{if }r\le\sigma.
\end{aligned}
\end{equation}
The norms agree when $r=\sigma$. In particular, $L^1(I;\Bw{s}{p})=\tn1(I;\Bw{s}{p})$. For $\sigma=\infty$ and finite $r$, only the second inequality applies.

For $0\le\lambda<\Lambda\le\infty$, we use the truncated seminorms of \cite[Section~2, p.~4]{FW}:
\[
\begin{aligned}
 \|f\|_{\tn r(I;\dot B^s_{p,\sigma})}^{\ell;\lambda}
 &=\big\|\bigl(2^{js}\|\De_jf\|_{L^r(I;L^p)}\bigr)_j\big\|_{\ell^\sigma(\{j:\,2^j\le\lambda\})},\\
 \|f\|_{\tn r(I;\dot B^s_{p,\sigma})}^{m;\lambda,\Lambda}
 &=\big\|\bigl(2^{js}\|\De_jf\|_{L^r(I;L^p)}\bigr)_j\big\|_{\ell^\sigma(\{j:\,\lambda<2^j\le\Lambda\})},\\
 \|f\|_{\tn r(I;\dot B^s_{p,\sigma})}^{h;\Lambda}
 &=\big\|\bigl(2^{js}\|\De_jf\|_{L^r(I;L^p)}\bigr)_j\big\|_{\ell^\sigma(\{j:\,2^j>\Lambda\})}.
\end{aligned}
\]
Replacing $\|\De_jf\|_{L^r(I;L^p)}$ by $\|\De_jf\|_p$ defines the spatial seminorms. For their ordinary time norms, take $L^r(I)$ after the sequence norm; for the weighted norms, insert $\om_j$. Smooth cutoffs such as $\Sl_N$ may extend the index range by finite blocks.

If $0\le\theta\le1$, $1\le r_1,r_2\le\infty$, $1/r=(1-\theta)/r_1+\theta/r_2$, and $s=(1-\theta)s_0+\theta s_1$, interpolation in time followed by H\"older's inequality for series yields
\begin{equation}\label{eq:CLinterpolation}
 \|f\|_{\tn r\Bw{s}{p}}
 \le \|f\|_{\tn{r_1}\Bw{s_0}{p}}^{1-\theta}
      \|f\|_{\tn{r_2}\Bw{s_1}{p}}^\theta .
\end{equation}

\begin{lemma}\label{lem:choose-weight}
Under \eqref{eq:data}, there exists an acceptable frequency weight,
depending only on $(a_0,u_0)$, such that $\om_j\to\infty$ and
\begin{equation}\label{eq:weighteddata}
\nn{a_0}_{\Bw{1/2}{2}}+
\nn{a_0}_{\Bw{3/2}{2}}+
\nn{u_0}_{\Bw{1/2}{2}}<\infty .
\end{equation}

\end{lemma}
\begin{proof}
Let $(d_j)_{j>0}\in\ell^1$ be the sum of the dyadic contributions to the three data norms. Choose integers $N_1\ge1$ and $N_{k+1}>N_k$ such that $\sum_{j\ge N_k}d_j\le2^{-2k}$. Set $\om_j=2^{\delta_0 k}$ on $[N_k,N_{k+1})$ and $\om_j=1$ for $j<N_1$. Each jump is by a factor of $2^{\delta_0}$, so \eqref{eq:weight} holds and
\[
 \sum_{j>0}\om_jd_j
 \le\sum_{0<j<N_1}d_j+
       \sum_{k\ge1}2^{\delta_0 k}\sum_{j\ge N_k}d_j
 \le\sum_{j>0}d_j+\sum_{k\ge1}2^{-(2-\delta_0)k}<\infty.
\]
For $j\le0$, \eqref{eq:data} gives
\[
 2^{j/2}\|a_{0,j},u_{0,j}\|_2
 \le 2^{2j}\|(a_0,u_0)\|_{\dot B^{-3/2}_{2,\infty}},\qquad
 2^{3j/2}\|a_{0,j}\|_2
 \le 2^{3j}\|a_0\|_{\dot B^{-3/2}_{2,\infty}}.
\]
Since $\om_j=1$ on these blocks, summing the two series gives \eqref{eq:weighteddata}.

\end{proof}

Fix $N_0=10$ as a common bound for the finite overlaps of the dyadic supports. For $1\le p\le q\le\infty$, Bernstein's inequality and the localized multiplier estimate \cite[Chapter 2]{BCD} give
\begin{equation}\label{eq:localization}
\begin{aligned}
 \|\partial^\alpha f\|_q
 &\le C_\alpha2^{j(|\alpha|+3/p-3/q)}\|f\|_p,
 &&\operatorname{supp}\widehat f\subset\{|\xi|\le C_02^j\},\\
 \|\De_jm(D)f\|_p
 &\le C_m2^{\ell j}\sum_{|k-j|\le N_0}\|f_k\|_p,
 &&m\text{ smooth and homogeneous of order }\ell.
\end{aligned}
\end{equation}
Multiplying the second inequality in \eqref{eq:localization} by $\om_j2^{j(s-\ell)}$ and summing gives the bound for the dyadic norms, since neighbouring weights have ratio at most $2^{\delta_0 N_0}$. If $s-\ell\le 3/p$, the dyadic series converges in $\mathcal S'$ to an element of $\mathcal S'_h$ and the estimate holds in $\tn r\Bw{s-\ell}{p}$; the endpoint is included because the blocks are summed in $\ell^1$ \cite[Proposition~2.30]{BCD}. Summing the Bernstein bounds gives the first three embeddings below. The last follows from the Sobolev embedding \cite[Chapter~1]{BCD}:
\begin{equation}\label{eq:embeddings}
 \B{3/p}{p}\hookrightarrow L^\infty,\qquad
 \B{1/2}{2}\hookrightarrow L^3,\qquad
 \B{3/2}{2}\hookrightarrow\B1{3},\qquad
 \dot H^{1/2}_3\hookrightarrow L^6.
\end{equation}

Bony's decomposition (\cite[Chapter~2]{BCD}) reads
\begin{equation}\label{eq:bony}
 fg=\dot T_fg+\dot T_gf+\dot R(f,g),\qquad
 \dot T_fg=\sum_k\Sl_{k-1}f\,g_k,
 \quad \dot R(f,g)=\sum_k f_k(g_{k-1}+g_k+g_{k+1}).
\end{equation}
The paraproducts involve $|j-k|\le N_0$,
while the remainder involves $j\le k+N_0$.
By \eqref{eq:weight},
$\om_j/\om_k\le1$ for $j\le k$ and
$\om_j/\om_k\le2^{\delta_0(j-k)}$ for $j>k$.
Hence
\begin{equation}\label{eq:weight-kernels}
\begin{aligned}
 \sup_k\sum_{j\le k+N_0}\frac{\om_j}{\om_k}
 2^{\sigma(j-k)}&<\infty
 &&(\sigma>0),\\
 \sup_k\sum_{j>k}\frac{\om_j}{\om_k}
 2^{-b(j-k)}&<\infty
 &&(b>\delta_0).
\end{aligned}
\end{equation}

The tame product estimates in \cite[Chapter 2]{BCD} and the weighted paraproduct bounds in \cite[Lemma 2.3]{GYZ} imply, for $s>0$ and $p=2$ or $8/3$,
\begin{align}
 \|fg\|_{\Bw{s}{p}}
 &\le C\bigl(\|f\|_\infty\|g\|_{\Bw{s}{p}}
                   +\|g\|_\infty\|f\|_{\Bw{s}{p}}\bigr),
 \label{eq:positiveprod}\\
 \|f\partial_\ell g\|_{\Bw{s}{p}}
 &\le C\bigl(\|f\|_\infty\|g\|_{\Bw{s+1}{p}}
                   +\|g\|_\infty\|f\|_{\Bw{s+1}{p}}\bigr).
 \label{eq:derivprod}
\end{align}
For the remainder, use \eqref{eq:weight-kernels} with $s>0$; a derivative on a low-frequency factor contributes $C2^k$. The unweighted case of \cite[Lemma~2.3(5)]{GYZ}, with $p=2$, $s_1=3/2$ and $s_2=\pm1/2$, gives
\begin{equation}\label{eq:critical-product}
 \|fg\|_{\B{s}{2}}
 \le C\|f\|_{\B{3/2}{2}}\|g\|_{\B{s}{2}},
 \qquad s=\tfrac12,-\tfrac12.
\end{equation}
Applying \eqref{eq:critical-product} to $f\partial_\ell g$, with \eqref{eq:localization}, H\"older's inequality in time and \eqref{eq:CLorder}, gives
\begin{align}
 \|f\cdot\nabla g\|_{L^1(I;\B{1/2}{2})}
 &\le C\|f\|_{\tn2(I;\B{3/2}{2})}
        \|g\|_{\tn2(I;\B{3/2}{2})},\label{eq:critical-time-full}\\
 \|f\cdot\nabla g\|_{L^1(I;\B{-1/2}{2})}
 &\le C\|f\|_{L^2(I;\B{3/2}{2})}
        \|g\|_{L^2(I;\B{1/2}{2})}.\label{eq:critical-negative}
\end{align}

We use the composition estimate of \cite[Lemma 2.5]{GYZ}. For $p=2$ or $8/3$ and $s=3/p$, if $F$ is smooth, $F(0)=0$, and $\|b\|_{L^\infty_{t,x}}\le R$, then
\begin{equation}\label{eq:compositionnew}
 \|F(b)\|_{\tn r\Bw{s}{p}}
 \le C_R\|b\|_{\tn r\Bw{s}{p}},\qquad 1\le r\le\infty.
\end{equation}
The dyadic proof in \cite[Lemma~2.5]{GYZ} has coefficients bounded by $C_R$ and summable kernels $2^{s(j-k)}$ for $j\le k$ and $2^{-(m-s-\delta_0)(j-k)}$ for $j>k$, where $m>s+\delta_0$. Taking $L^r_t$ before summation proves \eqref{eq:compositionnew}. In our applications, $b=\eps a$ takes values in $[-r_0,r_0]$ by \eqref{eq:positivity-prior}. Both $z\mapsto z/(1+z)$ and $z\mapsto P'(1+z)/(1+z)-1$ are smooth on a neighbourhood of this interval, so \eqref{eq:compositionnew} applies after smooth extension. If also $F'(0)=0$, write $F(b)=bF_1(b)$, where $F_1(0)=0$ and $\|F_1(b)\|_\infty\le C_R\|b\|_\infty$. By \eqref{eq:compositionnew} and \eqref{eq:positiveprod},
\begin{equation}\label{eq:quadratic}
 \|F(b)\|_{\Bw{s}{p}}
 \le C_R\|b\|_\infty\|b\|_{\Bw{s}{p}}.
\end{equation}
Apply \eqref{eq:quadratic} to $b\mapsto\int_0^b\left(\frac{P'(1+\tau)}{1+\tau}-1\right)\dd\tau$, whose value and derivative vanish at zero since $P'(1)=1$. The chain rule and the order-one multiplier estimate \eqref{eq:localization} give
\begin{equation}\label{eq:pressureweighted}
\begin{aligned}
 \nn{\eps^{-1}\left(\frac{P'(1+\eps a)}{1+\eps a}-1\right)\nabla a}_{\Bw{1/2}{2}}
 &=\eps^{-2}\nn{\nabla \int_0^{\eps a}\left(\frac{P'(1+\tau)}{1+\tau}-1\right)\dd\tau}_{\Bw{1/2}{2}}\\
 &\le C\eps^{-2}\|\eps a\|_\infty\|\eps a\|_{\Bw{3/2}{2}}
 =C\|a\|_\infty\|a\|_{\Bw{3/2}{2}}.
\end{aligned}
\end{equation}

\begin{lemma}\label{lem:viscprod}
For the viscous term with coefficient $b$, we have
\begin{equation}\label{eq:viscprod}
\|b\LL w\|_{\Bw{1/2}{2}}
\le C\bigl(\|b\|_{\B{9/8}{8/3}}\|w\|_{\Bw{5/2}{2}}
       +\|b\|_{\Bw{3/2}{2}}\|w\|_{\B{17/8}{8/3}}\bigr).
\end{equation}
\end{lemma}
\begin{proof}
By Bony's decomposition \eqref{eq:bony}, $\B{9/8}{8/3}\hookrightarrow L^\infty$ and the multiplier estimate \eqref{eq:localization},
\[
 \|\dot T_b(\LL w)\|_{\Bw{1/2}{2}}
 \le C\|b\|_{\B{9/8}{8/3}}
       \sum_k\om_k2^{k/2}\|\LL w_k\|_2
 \le C\|b\|_{\B{9/8}{8/3}}\|w\|_{\Bw{5/2}{2}}.
\]
For $\dot T_{\LL w}b$, \eqref{eq:localization} and $2^\ell\le2^k$ for $\ell\le k-2$ yield
\[
\begin{aligned}
 \|\Sl_{k-1}\LL w\|_\infty
 \le C\sum_{\ell\le k-2}2^{9\ell/8}\|\LL w_\ell\|_{8/3}\le C2^k\sum_\ell2^{\ell/8}\|\LL w_\ell\|_{8/3}
 \le C2^k\|w\|_{\B{17/8}{8/3}}.
\end{aligned}
\]
Hence, by \eqref{eq:weight},
\[
\begin{aligned}
 \|\dot T_{\LL w}b\|_{\Bw{1/2}{2}}
&\le C\sum_k\om_k2^{k/2}\|\Sl_{k-1}\LL w\|_\infty\|b_k\|_2\\
&\le C\|b\|_{\Bw{3/2}{2}}\|w\|_{\B{17/8}{8/3}}.
\end{aligned}
\]
For the remainder, H\"older's inequality and Bernstein inequality give
\[
\begin{aligned}
 \om_j2^{j/2}\|\De_j(b_k\LL w_\ell)\|_2\le C\frac{\om_j}{\om_k}2^{13(j-k)/8}
       \bigl(\om_k2^{3k/2}\|b_k\|_2\bigr)
       \bigl(2^{\ell/8}\|\LL w_\ell\|_{8/3}\bigr),
 \qquad |k-\ell|\le1,
\end{aligned}
\]
with $j\le k+N_0$. Summation by \eqref{eq:weight-kernels} proves \eqref{eq:viscprod}.
\end{proof}

\begin{lemma}\label{lem:comm}
For $s>0$, one has
\begin{equation}\label{eq:comm}
 \sum_j\om_j2^{sj}\|[u\cdot\nabla,\De_j]a\|_2
 \le C_s\bigl(\|\nabla u\|_\infty\|a\|_{\Bw{s}{2}}
              +\|a\|_\infty\|u\|_{\Bw{s+1}{2}}\bigr).
\end{equation}
\end{lemma}
\begin{proof}
Fix a component $u^m\partial_m$, with $1\le m\le3$. Apply \eqref{eq:bony} to $u^m\partial_m\De_ja$ and to $u^m\partial_m a$, then subtract:
\[
 [u^m\partial_m,\De_j]a=
 \underbrace{[\dot T_{u^m},\De_j]\partial_m a}_{I_j}
 +\underbrace{\dot T_{\partial_m\De_ja}u^m}_{II_j}
 -\underbrace{\De_j\dot T_{\partial_m a}u^m}_{III_j}
 +\underbrace{\dot R(u^m,\partial_m\De_ja)}_{IV_j}
 -\underbrace{\De_j\dot R(u^m,\partial_m a)}_{V_j}.
\]
Using the convolution kernel of $\De_j$ defined above,
\[
 [b,\De_j]f(x)=\int 2^{3j}\check\varphi(2^jy)(b(x)-b(x-y))f(x-y)\,\dd y
\]
the mean value bound $|b(x)-b(x-y)|\le|y|\|\nabla b\|_\infty$ and Young's convolution inequality give $\|[b,\De_j]f\|_2\le C2^{-j}\|\nabla b\|_\infty\|f\|_2$. Since $I_j$ involves only $|k-j|\le N_0$, \eqref{eq:weight} yields
\[
 \sum_j\om_j2^{sj}\|I_j\|_2
 \le C_s\|\nabla u\|_\infty\|a\|_{\Bw{s}{2}}.
\]

For $III_j$, the indices satisfy $|k-j|\le N_0$. For
\[
 IV_j=\sum_{k}\sum_{|\ell-k|\le1}u_k^m\partial_m\De_\ell\De_ja,
\]
only $|\ell-j|\le3$ contributes, hence $|k-j|\le4$. Apply \eqref{eq:localization} to the derivative of $a$, then use the neighbouring-weight bound \eqref{eq:weight}. This gives
\[
 \sum_j\om_j2^{sj}\bigl(\|III_j\|_2+\|IV_j\|_2\bigr)
 \le C_s\|a\|_\infty\|u\|_{\Bw{s+1}{2}}.
\]

For $II_j$ and $V_j$, the Fourier supports in \eqref{eq:bony} require $k\ge j-N_0$. Equation \eqref{eq:localization} gives
\[
 \begin{aligned}
 \|\Sl_{k-1}\partial_m\De_ja\|_\infty&\le C2^j\|a\|_\infty,\\
 \|u_k^m\partial_m(a_{k-1}+a_k+a_{k+1})\|_2
 &\le C2^k\|a\|_\infty\|u_k\|_2.
 \end{aligned}
\]
Consequently,
\[
 \begin{aligned}
 \sum_j\om_j2^{sj}\bigl(\|II_j\|_2+\|V_j\|_2\bigr)
 &\le C\|a\|_\infty\sum_k\om_k2^{(s+1)k}\|u_k\|_2
       \sum_{j\le k+N_0}\frac{\om_j}{\om_k}
       \bigl(2^{(s+1)(j-k)}+2^{s(j-k)}\bigr)\\
 &\le C_s\|a\|_\infty\|u\|_{\Bw{s+1}{2}},
 \end{aligned}
\]
where $s>0$ ensures summability by \eqref{eq:weight-kernels}. Summing over $m$ proves \eqref{eq:comm}.
\end{proof}

\subsection*{Acknowledgement}
This work was supported by the National Natural Science Foundation of China
(Grant Nos. 12661017, 12661048, 12561034) and the Jiangxi Province Natural Science
Foundation (Grant Nos. 2052BAC250004, 2052BAC200146).

\subsection*{Declaration of AI Assistance}
The central idea is to prove low Mach number limit without loss of
regularity building on the frequency envelope methods in Besov framework developed by the fourth author of this paper and his collaborators in~\cite{GYZ}. ChatGPT (OpenAI) assisted
with mathematical discussions, proof organization, and manuscript editing.
The authors directed the research and take full responsibility for all
mathematical arguments, results, and conclusions.

\phantomsection

\medskip
\noindent\begin{minipage}{\linewidth}
\small
School of Information Management and Mathematics,
Jiangxi University of Finance and Economics, \\ Nanchang 330032, China\\[3pt]
\textit{E-mail:} \href{mailto:lichengxiang@stu.jxufe.edu.cn}{\texttt{lichengxiang@stu.jxufe.edu.cn}} (Chenxiang Li)\\
\href{mailto:nculimin@gmail.com}{\texttt{nculimin@gmail.com}} (Min Li)\\
\href{mailto:liyatao@jxufe.edu.cn}{\texttt{liyatao@jxufe.edu.cn}} (Yatao Li)\\
\href{mailto:minghuayang@jxufe.edu.cn}{\texttt{minghuayang@jxufe.edu.cn}} (Minghua Yang)
\end{minipage}
\end{document}